\documentclass[11pt,a4paper]{article}
\usepackage[margin=25mm]{geometry}
\usepackage[T1]{fontenc}
\usepackage{lmodern}
\usepackage{amsmath,amssymb,amsthm,mathtools}
\usepackage{graphicx,array,booktabs,longtable}
\usepackage{ltcaption}
\usepackage{enumitem,nccmath,float,setspace,bm,authblk}
\usepackage[colorlinks=true,linkcolor=blue,citecolor=blue,urlcolor=blue]{hyperref}

\AddToHook{env/longtable*/begin}{}
\theoremstyle{plain}
\newtheorem{theorem}{Theorem}[section]
\newtheorem{lemma}[theorem]{Lemma}

\theoremstyle{definition}

\theoremstyle{remark}

\newcommand{\Z}{\mathbb Z}

\setlist[enumerate]{leftmargin=2.8em,itemsep=2pt,topsep=4pt}
\allowdisplaybreaks[2]
\title{Further results on cyclic relative difference families with block size four}
\author{%
	Zian~Zhang, Junling~Zhou and Yanxun~Chang\\
	{\small\textit{School of Mathematics and Statistics,
			Beijing Jiaotong University,}}\\
	{\small\textit{Beijing, 100044, P.R.~China}}\\
	{\small\textit{zazhang@bjtu.edu.cn;\enspace
			jlzhou@bjtu.edu.cn;\enspace
			yxchang@bjtu.edu.cn}}
}
\date{}
\begin{document}
	\maketitle
	\vspace{-2em}
	
	\begin{abstract}
		This paper establishes new existence results for cyclic relative
	difference families with block size four. For $h\in\{8,12,16,18,24,36\}$, a $(gh,h,4,1)$-CDF is proved to exist
	if and only if $gh\equiv h\pmod{12}$, $g\ge5$, and $(g,h)\ne(5,12)$.
	We also prove that a $(25h,h,4,1)$-CDF exists for every integer $h>1$ satisfying $h\equiv1,5,7,11\pmod{12}$.
	These results can be used to further extend the existence for $(gh,h,4,1)$-CDFs.
	\end{abstract}
	

	\section{Introduction}
		
	Let $\mathbb Z_v$ denote the additive group of integers modulo $v$,
	and let $\biguplus$ denote multiset union. Given a finite group $(G,+)$
	and an integer $2\le k\le |G|$, a $(G,k,1)$-\emph{difference packing}
	(briefly DP) is a collection $\mathcal A$ of $k$-subsets of $G$,
	called \emph{base blocks}, such that every nonzero element of $G$
	occurs at most once in the difference multiset
	\[
	\Delta\mathcal A
	:= \biguplus_{A\in\mathcal A}\Delta A
	:= \biguplus_{A\in\mathcal A}
	\{x-y : x,y\in A,\ x\ne y\}.
	\]
	The set of elements of $G$ that do not occur in $\Delta\mathcal A$
	is called the \emph{difference leave} of $\mathcal A$.
	When $G=\mathbb Z_v$, such a packing is called a
	\emph{cyclic difference packing} (briefly CDP).
	
	If the difference leave of a $(G,k,1)$-DP $\mathcal F$ is a proper
	subgroup $H$ of $G$, then $\mathcal F$ is called a
	$(G,H,k,1)$-\emph{relative difference family}. In this case, $\Delta\mathcal F$
	contains every element of $G\setminus H$ exactly once and no
	element of $H$.
	
	Each base block contributes $k(k-1)$ differences, so
	$|\mathcal F|=(|G|-|H|)/(k(k-1))$.
	Moreover, a base block contains at most one element from each right
	coset of $H$, since two elements in the same right coset have a
	difference in $H$. Thus necessary conditions for existence are
	$|G|\equiv |H|\pmod{k(k-1)}$ and $|G|\ge k|H|$.
	
	When $G=\mathbb Z_{gh}$, its unique subgroup of order $h$ is
	$H=g\mathbb Z_{gh}=\{0,g,\ldots,(h-1)g\}$.
	A $(\mathbb Z_{gh},H,k,1)$-relative difference family is called a
	\emph{cyclic relative difference family} (briefly, a $(gh,h,k,1)$-CDF).
	In this paper, we study the existence of such families with block
	size $k=4$.
	
	For $k=4$, the above conditions give $gh\equiv h\pmod{12}$ and
	$g\ge4$. By \cite[Lemma~2.9]{ZhaoEtAl2024}, no $(4h,h,4,1)$-CDF
	exists for any positive integer $h$. We therefore obtain the following necessary conditions
	for the existence of a $(gh,h,4,1)$-CDF.
	
	\begin{lemma}\label{lem:cdf-four-necessary}
		Let $g$ and $h$ be positive integers.
		If a $(gh,h,4,1)$-CDF exists, then
		$g\ge5$ and $gh\equiv h\pmod{12}$.
	\end{lemma}
	
	The existence problem for cyclic difference families has a long
	history and is closely connected with the construction of cyclic
	block designs. For block size three, Peltesohn \cite{Peltesohn1939} solved
	Heffter's classical difference problems, establishing the foundations
	of the existence theory for cyclic Steiner triple systems.
	Wang and Chang \cite{WangChang2009} subsequently determined
	the spectrum of cyclic relative difference families with block
	size three for arbitrary forbidden subgroup orders.
	For block size four, Bose \cite{Bose1939} developed finite-field
	constructions admitting a multiplier of order three.
	Buratti \cite{Buratti1995Bose,Buratti1995PrimePower} refined
	the conditions for these constructions and obtained further
	existence results over finite fields. Chen and Zhu \cite{ChenZhu1999}
    then settled the corresponding existence problem in the additive groups of finite fields.
	In particular, a $(p,4,1)$-CDF exists for every prime $p\equiv1\pmod{12}$.
	For composite orders, recursive and direct constructions
	have played complementary roles. Buratti \cite{Buratti1998} developed recursive constructions
	for difference matrices and relative difference families,
	providing a means of obtaining larger families from smaller ones.
	Zhang, Feng and Wang \cite{ZhangFengWang2022} subsequently
	settled the existence problem for cyclic designs with block size four.
	In terms of cyclic relative difference families, their result
	can be stated as follows.
	
	\begin{theorem}\textup{\cite{ZhangFengWang2022}}
		\label{thm:zfw-small-h}
		For $h\in\{1,4\}$, there exists a $(gh,h,4,1)$-CDF
		if and only if $g\ge5$, $gh\equiv h\pmod{12}$, and
		$(g,h)\notin\{(25,1),(7,4)\}$.
	\end{theorem}
	
	Using related direct constructions, Zhao et al.\
	\cite[Theorem~1.2]{ZhaoEtAl2024} determined the existence spectrum
	for forbidden subgroup orders $2$, $3$, and $6$.
	
	\begin{theorem}\textup{\cite{ZhaoEtAl2024}}
		\label{thm:zhao-small-h}
		For $h\in\{2,3,6\}$, there exists a $(gh,h,4,1)$-CDF
		if and only if $g\ge5$, $gh\equiv h\pmod{12}$, and
		$(g,h)\notin\{(9,3),(5,6)\}$.
	\end{theorem}
	
	Combining these results with recursive constructions based on
	cyclic difference matrices, Zhao et al.\
	\cite[Theorem~2.1]{ZhaoEtAl2024} obtained the following
	general existence result.
	
	\begin{theorem}\textup{\cite{ZhaoEtAl2024}}
		\label{thm:zhao-general}
		Let $g$ and $h$ be positive integers. There exists a $(gh,h,4,1)$-CDF
		if and only if $gh\equiv h\pmod{12}$ and $g\ge5$, except for
		$(g,h)\in\{(9,3),(5,6)\}$ and except possibly in the following cases.
		\begin{enumerate}[font=\upshape]
			\item $h\equiv1,5,7,11\pmod{12}$ and $g=25$;
			\item $h\in\{9,27\}$ and $g\equiv1\pmod{4}$;
			\item $h\equiv3,9\pmod{12}$ and $g=9$;
			\item $h\equiv8,16\pmod{24}$ and $g\equiv1\pmod{3}$;
			\item $h\equiv4,20\pmod{24}$ and $g=7$;
			\item $h\equiv6\pmod{12}$ and $g=5$;
			\item $h=18$ and $g\equiv1\pmod{2}$;
			\item $h=54$ and $g\equiv3,5\pmod{6}$;
			\item $h\equiv0\pmod{24}$ and $g\ge5$;
			\item $h\equiv12\pmod{24}$, $g\equiv0,2\pmod{3}$, and $g\ge5$;
			\item $h\in\{12,36\}$, $g\equiv1\pmod{3}$, and $g\ge10$.
		\end{enumerate}
	\end{theorem}
	
	The present paper continues the study of the existence of $(gh,h,4,1)$-CDFs.
	In Section~2, we determine the existence spectrum for each
	$h\in\{8,12,16,18,24,36\}$.
	In Section~3, we resolve the existence problem for
	$g=25$ and $h\equiv1,5,7,11\pmod{12}$.

	\section[Constructions of (gh,h,4,1)-CDFs]{Constructions of $(gh,h,4,1)$-CDFs}
	
	In this section, we prove the following theorem.
	
	\begin{theorem}\label{thm:main}
		For $h\in\{8,12,16,18,24,36\}$, there exists a
		$(gh,h,4,1)$-CDF if and only if
		$gh\equiv h\pmod{12}$, $g\ge5$, and $(g,h)\ne(5,12)$.
	\end{theorem}
	
	\subsection{Construction framework}
	
	Following \cite{LDF}, let $\mathcal{B}$ be a collection of ordered
	$k$-tuples over $\mathbb{Z}_v$, where $k\ge 2$ and repeated entries
	are allowed. For each $(b_0,\ldots,b_{k-1})\in\mathcal{B}$ and each
	pair of positions $i<j$, put $d=j-i$. For every $0\le \ell<d$,
	the pair contributes weight $1/d$ to each of the residues
	$b_j-b_i+\ell$ and $b_i-b_j-\ell-1$ modulo $v$. We call
	$\mathcal{B}$ a \emph{layered difference family}, or a
	$(v,k,\lambda)$-LDF, if every element of $\mathbb{Z}_v$ receives
	total weight $\lambda$, counting all contributions with multiplicity.

	In our constructions, the ordered blocks of an LDF provide a framework for constructing
	cyclic difference families.	
	For $h\in\{8,12,18,24\}$, we use the
	$(72,4,1)$-LDF underlying the constructions in
	\cite{ZhangFengWang2022,ZhaoEtAl2024}.
	To ensure that no difference in the required CDF lies in
	$\{0,g,2g,\ldots,(h-1)g\}$, we construct a different $(72,4,1)$-LDF
	for $h=16$ and a $(108,4,1)$-LDF for $h=36$.
	
	\begin{lemma}\label{lem:ldf72}
		There exists a $(72,4,1)$-LDF with the following base blocks:
		\[
		\begin{array}{lll}
			B_1=(0,3,23,15),&
			B_2=(0,11,37,15),&
			B_3=(0,25,47,15),\\[2pt]
			B_4=(0,10,28,0),&
			B_5=(0,14,33,0),&
			B_6=(0,6,42,0).
		\end{array}
		\]
	\end{lemma}

	\begin{lemma}\label{lem:ldf108}
		There exists a $(108,4,1)$-LDF with the following base blocks:
		\[
		\begin{array}{lll}
			B_1=(0,29,41,0),&
			B_2=(0,35,15,0),&
			B_3=(0,49,31,0),\\[2pt]
			B_4=(0,38,15,3),&
			B_5=(0,50,25,3),&
			B_6=(0,52,41,3),\\[2pt]
			B_7=(0,39,25,6),&
			B_8=(0,51,27,6),&
			B_9=(0,53,43,6).
		\end{array}
		\]
	\end{lemma}
	
	Both LDFs can be verified by the method analogous
	to that used in the proof of  \cite[Lemma~3.2]{LDF}.
	
	In the constructions below, most base blocks have the form
	\[
	C_{r,i}
	=
	\bigl\{
	b_{r,j}t+ji+\epsilon_{r,j}:0\le j\le3
	\bigr\},
	\qquad i\in I_r,
	\]
	where $(b_{r,0},b_{r,1},b_{r,2},b_{r,3})$ is a base block of
	the chosen LDF, $t$ is an integer parameter, and all entries
	are interpreted in $\mathbb Z_{gh}$.
	The LDF determines the coefficients of $t$, while the index
	sets $I_r$ and the integer $\epsilon_{r,j}$ are chosen
	for balance in each construction. Together with a small collection of
	supplementary base blocks, these choices ensure that every
	element of $\mathbb Z_{gh}\setminus H$ occurs exactly once
	as a difference and that no element of $H$ occurs.
	We now present the constructions based on this framework.

	\subsection{Explicit constructions}
	\begin{lemma}\label{16}
		For every integer $g\geq19$ with $g\equiv1\pmod{3}$, there exists a $(16g,16,4,1)$-CDF with difference leave $\{\,ig:0\leq i\leq15\,\}$.
	\end{lemma}

	\begin{proof}
		Write $g=9s+u$, where $s\ge2$ and $u\in\{1,4,7\}$.
		We distinguish two cases.
		
		Suppose first that $u\in\{1,4\}$, and put $t=2s$.
		Then $t\ge4$ is even, $g=9t/2+u$, and $16g=72t+16u$.
		It therefore suffices to construct a $(72t+16u,4,1)$-CDP
		with difference leave $\{i(9t/2+u):0\le i\le15\}$.
		The required numbers of base blocks are $6t$ and $6t+4$
		for $u=1$ and $u=4$, respectively.
		We construct the base blocks in two parts. For the first part, we use
		the $(72,4,1)$-LDF from Lemma~\ref{lem:ldf72} to obtain the following $6t-24$ base blocks.
		
		\begin{center}
			\begin{tabular}{llll}
				$\{0$, & $3t+a_1+i$, & $23t+a_2+2i$, & $15t+a_3+3i\}$,\\
				$\{0$,& $11t+b_1+i$, & $37t+b_2+2i$, & $15t+b_3+3i\}$,\\
				$\{0$, & $25t+c_1+i$, & $47t+c_2+2i$, & $15t+c_3+3i\}$,\\
				$\{0$, & $10t+d_1+i$, & $28t+d_2+2i$, & $d_3+3i\}$,\\
				$\{0$, & $14t+e_1+i$, & $33t+e_2+2i$, & $e_3+3i\}$,\\
				$\{0$, & $6t+f_1+i$, & $42t+f_2+2i$, & $f_3+3i\}$,\\
			\end{tabular}
		\end{center}
		where $1\leq i\leq t-2$, $i\neq \lfloor t/2\rfloor, \lfloor t/4\rfloor$, and $a_j,b_j,c_j,d_j,e_j,f_j$ for $1\leq j\leq 3$ are given in the following table:

		\begin{center}
			\resizebox{\linewidth}{!}{%
				\begin{tabular}{|l|l|lll|lll|lll|lll|lll|lll|}\hline
					$u$ & $t\bmod4$ & $a_1$ & $a_2$ & $a_3$ & $b_1$ & $b_2$ & $b_3$ & $c_1$ & $c_2$ & $c_3$ & $d_1$ & $d_2$ & $d_3$ & $e_1$ & $e_2$ & $e_3$ & $f_1$ & $f_2$ & $f_3$\\\hline
					
					$1$ & $0$
					& $1$ & $6$ & $5$  & $5$ & $10$ & $6$ & $6$ & $11$ & $4$  & $3$ & $7$ & $0$ & $4$ & $9$ & $1$ & $2$ & $10$  & $2$
					\\
					$1$ & $2$
					& $2$ & $6$ & $5$  & $4$ & $10$ & $6$ & $6$ & $11$ & $4$  & $3$ & $7$ & $0$ & $3$ & $9$ & $1$ & $1$ & $10$  & $2$
					\\
					
					$4$ & $0$
					& $3$ & $22$ & $16$ & $10$ & $34$ & $14$ & $23$ & $43$ & $15$  & $8$ & $24$ & $1$ & $14$ & $31$ & $2$ & $4$ & $39$ & $3$
					\\
					$4$ & $2$
					& $4$ & $22$ & $16$ & $9$ & $34$ & $14$ & $23$ & $43$ & $15$  & $8$ & $24$ & $1$ & $13$ & $31$ & $2$ & $3$ & $39$ & $3$
					\\\hline
					
				\end{tabular}%
			}
		\end{center}
		
		The remaining base blocks for $u\in\{1,4\}$ are given later in the table together with the case $u=7$.

		Now suppose that $u=7$, and put $t=2s+1$. Then $t\ge5$ is odd, $g=(9t+5)/2$, and $16g=72t+40$.
		It therefore suffices to construct a $(72t+40,4,1)$-CDP with difference leave $\{i(9t+5)/2:0\le i\le15\}$.
		The required number of base blocks is $6t+2$. Again, we divide the base blocks into two parts.
		The first part consists of $6t-24$ base blocks, following the same pattern as in the preceding case:
		
		\begin{center}
			\resizebox{\linewidth}{!}{%
				\begin{tabular}{|l|l|lll|lll|lll|lll|lll|lll|}\hline
					$u$ & $t\bmod4$ & $a_1$ & $a_2$ & $a_3$ & $b_1$ & $b_2$ & $b_3$ & $c_1$ & $c_2$ & $c_3$ & $d_1$ & $d_2$ & $d_3$ & $e_1$ & $e_2$ & $e_3$ & $f_1$ & $f_2$ & $f_3$\\\hline
					
					$7$ & $1$
					& $0$ & $12$ & $8$  & $6$ & $22$ & $9$ & $14$ & $27$ & $10$  & $6$ & $16$ & $1$ & $9$ & $19$ & $2$ & $3$ & $25$  & $3$
					\\
					$7$ & $3$
					& $1$ & $12$ & $8$  & $5$ & $21$ & $9$ & $14$ & $27$ & $10$  & $6$ & $16$ & $1$ & $8$ & $20$ & $2$ & $4$ & $25$  & $3$
					\\\hline
				\end{tabular}%
			}
		\end{center}
		
		The remaining base blocks are listed below according to the classification of $u$ and $t$.

		\begingroup
		\setlength{\LTleft}{2em}
		\setlength{\LTright}{\LTleft}
		\fontsize{9}{12}\selectfont
		\renewcommand{\arraystretch}{1.3}
		\setlength{\tabcolsep}{4pt}
		\setlength{\LTpre}{6pt}
		\setlength{\LTpost}{6pt}
		\begin{longtable*}{@{\extracolsep{\fill}}lll@{}}
			\hline
			\endfirsthead
			\hline
			\endhead
			\multicolumn{3}{r@{}}{\textit{(continued on next page)}}\\
			\endfoot
			\hline
			\endlastfoot
			\multicolumn{3}{l}{ $u=1$, $t\equiv 0\pmod{4}$ }\\*
			\hline
			$\{ 0, 1, \frac{3t}{4} + 1, \frac{225t}{4} + 11 \}$ &
			$\{ 0, \frac{3t}{4} + 2, \frac{85t}{2} + 10, \frac{123t}{2} + 13 \}$ &
			$\{ 0, \frac{3t}{2}, 26t + 5, \frac{125t}{2} + 13 \}$ \\
			$\{ 0, 3t - 2, 18t + 2, 48t + 10 \}$ &
			$\{ 0, 3t - 1, 3t + 1, 69t + 16 \}$ &
			$\{ 0, \frac{13t}{4} + 1, \frac{105t}{4} + 5, \frac{225t}{4} + 12 \}$ \\
			$\{ 0, 4t, 27t + 5, 64t + 12 \}$ &
			$\{ 0, 4t + 1, \frac{47t}{2} + 6, 38t + 10 \}$ &
			$\{ 0, 4t + 2, 27t + 8, \frac{133t}{2} + 16 \}$ \\
			$\{ 0, 5t, 20t + 5, 33t + 8 \}$ &
			$\{ 0, 5t + 1, \frac{77t}{4} + 5, \frac{177t}{4} + 9 \}$ &
			$\{ 0, 6t, 41t + 8, 49t + 9 \}$ \\
			$\{ 0, \frac{15t}{2} + 1, \frac{41t}{2} + 5, \frac{111t}{2} + 12 \}$ &
			$\{ 0, \frac{31t}{4} + 1, \frac{87t}{2} + 9, \frac{199t}{4} + 11 \}$ &
			$\{ 0, 8t + 2, 22t + 5, 66t + 14 \}$ \\
			$\{ 0, 8t + 5, 15t + 6, 69t + 19 \}$ &
			$\{ 0, 10t + 2, 31t + 7, 42t + 11 \}$ &
			$\{ 0, 10t + 3, \frac{23t}{2} + 5, 50t + 12 \}$ \\
			$\{ 0, 11t + 5, 29t + 6, \frac{91t}{2} + 11 \}$ &
			$\{ 0, 14t + 2, 35t + 6, 47t + 11 \}$ &
			$\{ 0, 15t + 3, \frac{37t}{2} + 4, \frac{55t}{2} + 7 \}$ \\
			$\{ 0, 19t + 4, \frac{51t}{2} + 6, 27t + 7 \}$ &
			$\{ 0, \frac{81t}{4} + 5, \frac{61t}{2} + 8, 52t + 12 \}$ &
			$\{ 0, 25t + 6, 32t + 8, \frac{201t}{4} + 12 \}$ \\*
			\hline
			
			\multicolumn{3}{l}{$u=1$, $t\equiv 2\pmod{4}$}\\*
			\hline
			$\{0, 1, 15t+6, \frac{63t+18}{4}\}$ &
			$\{0, \frac{3t-2}{4}, \frac{111t+30}{4}, \frac{183t+42}{4}\}$ &
			$\{0, \frac{3t+2}{4}, \frac{143t+30}{4}, \frac{243t+50}{4}\}$ \\
			$\{0, \frac{3t}{2}, \frac{19t}{2}+3, \frac{127t+30}{4}\}$ &
			$\{0, \frac{3t}{2}+1, \frac{73t}{2}+9, \frac{87t}{2}+10\}$ &
			$\{0, \frac{3t}{2}+2, \frac{55t}{2}+7, \frac{75t}{2}+9\}$ \\
			$\{0, 3t-3, 11t+2, 57t+12\}$ &
			$\{0, 3t+1, 6t-1, 6t+1\}$ &
			$\{0, 3t+2, 43t+9, 51t+13\}$ \\
			$\{0, \frac{7t}{2}+2, \frac{65t}{2}+8, \frac{95t}{2}+10\}$ &
			$\{0, 4t+1, 37t+10, 58t+15\}$ &
			$\{0, 5t-1, \frac{29t}{2}+3, \frac{111t}{2}+11\}$ \\
			$\{0, \frac{11t}{2}, \frac{25t}{2}+2, \frac{33t}{2}+4\}$ &
			$\{0, \frac{25t+2}{4}, \frac{81t+14}{4}, \frac{101t+22}{4}\}$ &
			$\{0, \frac{13t}{2}+1, 14t+2, \frac{111t}{2}+10\}$ \\
			$\{0, 7t, 30t+5, 60t+13\}$ &
			$\{0, 8t+1, \frac{73t+14}{4}, 40t+8\}$ &
			$\{0, 8t+2, \frac{53t}{2}+6, 47t+10\}$ \\
			$\{0, 9t+3, \frac{39t}{2}+6, 66t+16\}$ &
			$\{0, 10t+3, 31t+7, 44t+9\}$ &
			$\{0, 11t+3, 24t+6, 49t+10\}$ \\
			$\{0, \frac{23t}{2}+4, \frac{77t+22}{4}, \frac{67t}{2}+8\}$ &
			$\{0, 19t+6, 22t+5, 49t+12\}$ &
			$\{0, \frac{47t}{2}+5, \frac{157t+30}{4}, \frac{85t}{2}+9\}$ \\*
			\hline
			
			\multicolumn{3}{l}{ $u=4$, $t\equiv 0\pmod{4}$ }\\*
			\hline
			$\{ 0, 1, 6t + 2, 18t + 12 \}$ &
			$\{ 0, 2, 33t + 31, 58t + 53 \}$ &
			$\{ 0, \frac{3t}{4} + 1, \frac{177t}{4} + 41, \frac{225t}{4} + 50 \}$ \\
			$\{ 0, \frac{3t}{4} + 2, 20t + 19, 23t + 22 \}$ &
			$\{ 0, \frac{3t}{4} + 3, \frac{25t}{4} + 4, \frac{85t}{2} + 39 \}$ &
			$\{ 0, \frac{3t}{2} + 2, 21t + 19, \frac{121t}{2} + 54 \}$ \\
			$\{ 0, \frac{3t}{2} + 3, \frac{13t}{2} + 4, 43t + 39 \}$ &
			$\{ 0, 3t - 2, 11t + 7, 39t + 32 \}$ &
			$\{ 0, 3t, 15t + 13, 25t + 20 \}$ \\
			$\{ 0, 3t + 1, 35t + 29, 49t + 41 \}$ &
			$\{ 0, 3t + 2, 41t + 35, 60t + 50 \}$ &
			$\{ 0, \frac{13t}{4} + 3, \frac{63t}{4} + 16, \frac{47t}{2} + 22 \}$ \\
			$\{ 0, 4t + 3, 48t + 43, 53t + 47 \}$ &
			$\{ 0, 4t + 4, 7t + 3, 49t + 45 \}$ &
			$\{ 0, 6t + 3, 18t + 14, 36t + 29 \}$ \\
			$\{ 0, \frac{15t}{2} + 6, \frac{131t}{4} + 29, \frac{231t}{4} + 50 \}$ &
			$\{ 0, 8t + 6, 36t + 33, \frac{91t}{2} + 40 \}$ &
			$\{ 0, 8t + 7, 28t + 23, 59t + 51 \}$ \\
			$\{ 0, 8t + 8, 15t + 14, \frac{105t}{4} + 24 \}$ &
			$\{ 0, 8t + 10, 12t + 12, 38t + 34 \}$ &
			$\{ 0, 9t + 7, \frac{21t}{2} + 8, \frac{51t}{2} + 23 \}$ \\
			$\{ 0, \frac{19t}{2} + 8, 24t + 22, \frac{103t}{2} + 45 \}$ &
			$\{ 0, 10t + 8, 29t + 24, 61t + 54 \}$ &
			$\{ 0, 11t + 9, 25t + 23, 31t + 27 \}$ \\
			$\{ 0, \frac{33t}{2} + 14, 20t + 17, \frac{107t}{2} + 48 \}$ &
			$\{ 0, 21t + 21, 32t + 29, 39t + 34 \}$ &
			$\{ 0, \frac{43t}{2} + 20, \frac{127t}{4} + 28, \frac{95t}{2} + 43 \}$ \\
			$\{ 0, 23t + 21, 30t + 25, 30t + 28 \}$ &
			&
			\\*
			\hline
			
			\multicolumn{3}{l}{$u=4$, $t\equiv 2\pmod{4}$}\\*
			\hline
			$\{0, 1, \frac{3t}{2}+2, 7t+3\}$ &
			$\{0, 2, 42t+42, 60t+56\}$ &
			$\{0, 3, 18t+15, 46t+42\}$ \\
			$\{0, \frac{3t+6}{4}, \frac{33t}{2}+16, 65t+59\}$ &
			$\{0, \frac{3t}{2}+3, \frac{61t}{2}+28, 67t+64\}$ &
			$\{0, 3t-2, 6t, 64t+54\}$ \\
			$\{0, 3t, 18t+13, 65t+57\}$ &
			$\{0, 3t+1, 15t+14, 51t+44\}$ &
			$\{0, 3t+3, 25t+23, 60t+52\}$ \\
			$\{0, \frac{13t+14}{4}, \frac{25t+10}{4}, \frac{85t}{2}+38\}$ &
			$\{0, \frac{7t}{2}+4, 14t+12, \frac{105t}{2}+46\}$ &
			$\{0, 4t+5, 40t+36, \frac{247t+226}{4}\}$ \\
			$\{0, 5t+5, 19t+16, 51t+46\}$ &
			$\{0, 6t+2, 18t+11, 39t+32\}$ &
			$\{0, 6t+3, 25t+21, 36t+28\}$ \\
			$\{0, 7t+4, 40t+35, 60t+53\}$ &
			$\{0, 8t+6, 31t+29, 44t+41\}$ &
			$\{0, 9t+7, \frac{55t}{2}+23, 42t+36\}$ \\
			$\{0, \frac{19t}{2}+8, \frac{33t}{2}+14, 42t+37\}$ &
			$\{0, \frac{19t}{2}+9, \frac{101t+90}{4}, \frac{199t+178}{4}\}$ &
			$\{0, 11t+9, 14t+13, 34t+30\}$ \\
			$\{0, 13t+11, 21t+19, 62t+56\}$ &
			$\{0, 15t+12, \frac{63t+50}{4}, 46t+40\}$ &
			$\{0, \frac{33t}{2}+15, 28t+24, 43t+40\}$ \\
			$\{0, \frac{73t+62}{4}, \frac{105t+98}{4}, \frac{75t}{2}+33\}$ &
			$\{0, 19t+17, 23t+20, 47t+42\}$ &
			$\{0, \frac{81t+70}{4}, 21t+17, \frac{129t}{2}+58\}$ \\
			$\{0, \frac{43t}{2}+20, 34t+31, 42t+38\}$ & & \\*
			\hline
			
			\multicolumn{3}{l}{ $u=7$, $t\equiv 1\pmod{4}$ }\\*
			\hline
			$\{ 0, 1, 3t - 1, 18t + 7 \}$ &
			$\{ 0, 2, 6t + 3, 25t + 12 \}$ &
			$\{ 0, \frac{3t + 1}{4}, 26t + 14, 40t + 23 \}$ \\
			$\{ 0, \frac{3t + 5}{4}, \frac{33t + 17}{2}, \frac{143t + 73}{4} \}$ &
			$\{ 0, \frac{3t + 9}{4}, \frac{31t + 17}{4}, \frac{81t + 47}{4} \}$ &
			$\{ 0, \frac{3t - 1}{2}, 35t + 18, 39t + 21 \}$ \\
			$\{ 0, \frac{3t + 3}{2}, 5t + 1, 18t + 8 \}$ &
			$\{ 0, 4t - 1, 12t + 5, 18t + 5 \}$ &
			$\{ 0, 4t, 11t + 5, 50t + 27 \}$ \\
			$\{ 0, 4t + 1, 43t + 24, 47t + 26 \}$ &
			$\{ 0, \frac{11t + 1}{2}, 42t + 22, 49t + 25 \}$ &
			$\{ 0, \frac{13t + 5}{2}, \frac{89t + 49}{2}, 46t + 25 \}$ \\
			$\{ 0, 8t + 4, 36t + 19, 49t + 27 \}$ &
			$\{ 0, 8t + 5, 14t + 7, 62t + 36 \}$ &
			$\{ 0, 8t + 7, 28t + 17, 47t + 27 \}$ \\
			$\{ 0, \frac{19t + 11}{2}, 20t + 11, \frac{93t + 53}{2} \}$ &
			$\{ 0, 10t + 5, \frac{49t + 27}{2}, \frac{161t + 91}{4} \}$ &
			$\{ 0, 11t + 6, 23t + 12, 63t + 34 \}$ \\
			$\{ 0, \frac{45t + 23}{4}, \frac{105t + 63}{4}, \frac{59t + 31}{2} \}$ &
			$\{ 0, \frac{23t + 11}{2}, \frac{37t + 19}{2}, 67t + 38 \}$ &
			$\{ 0, 12t + 7, \frac{111t + 61}{4}, \frac{247t + 137}{4} \}$ \\
			$\{ 0, 14t + 8, 24t + 14, 60t + 32 \}$ &
			$\{ 0, \frac{57t + 35}{4}, \frac{41t + 23}{2}, \frac{129t + 71}{2} \}$ &
			$\{ 0, 21t + 12, 42t + 23, 42t + 26 \}$ \\
			$\{ 0, \frac{43t + 27}{2}, 31t + 18, 52t + 31 \}$ &
			$\{ 0, 27t + 16, 30t + 16, 42t + 25 \}$ &
			\\*
			\hline
			\multicolumn{3}{l}{ $u=7$, $t\equiv 3\pmod{4}$ }\\*
			\hline
			$\{ 0, 1, \frac{3t + 3}{4}, \frac{225t + 137}{4} \}$ &
			$\{ 0, 2, 4t + 2, 19t + 12 \}$ &
			$\{ 0, \frac{3t - 1}{2}, 18t + 7, 25t + 10 \}$ \\
			$\{ 0, \frac{3t + 1}{2}, \frac{127t + 71}{4}, 46t + 25 \}$ &
			$\{ 0, \frac{3t + 3}{2}, 40t + 23, \frac{131t + 73}{2} \}$ &
			$\{ 0, 3t - 2, 24t + 11, 57t + 32 \}$ \\
			$\{ 0, \frac{13t + 1}{4}, \frac{41t + 21}{4}, 64t + 36 \}$ &
			$\{ 0, \frac{7t + 1}{2}, 11t + 5, 14t + 6 \}$ &
			$\{ 0, 4t + 3, 25t + 14, \frac{119t + 69}{2} \}$ \\
			$\{ 0, 4t + 4, 10t + 6, 42t + 25 \}$ &
			$\{ 0, 6t + 1, 18t + 5, 72t + 37 \}$ &
			$\{ 0, \frac{25t + 13}{4}, \frac{131t + 75}{4}, \frac{183t + 99}{4} \}$ \\
			$\{ 0, \frac{31t + 19}{4}, \frac{87t + 51}{4}, 44t + 25 \}$ &
			$\{ 0, 8t + 6, \frac{87t + 51}{2}, 49t + 28 \}$ &
			$\{ 0, 8t + 7, 27t + 16, 34t + 20 \}$ \\
			$\{ 0, \frac{19t + 13}{2}, \frac{43t + 25}{2}, \frac{107t + 61}{2} \}$ &
			$\{ 0, 10t + 5, 43t + 25, 46t + 24 \}$ &
			$\{ 0, \frac{23t + 9}{2}, 21t + 10, 42t + 22 \}$ \\
			$\{ 0, 12t + 5, 25t + 12, 30t + 14 \}$ &
			$\{ 0, 12t + 7, 15t + 7, 43t + 24 \}$ &
			$\{ 0, 14t + 7, 23t + 13, 53t + 29 \}$ \\
			$\{ 0, \frac{29t + 15}{2}, \frac{59t + 33}{2}, \frac{103t + 59}{2} \}$ &
			$\{ 0, \frac{63t + 31}{4}, \frac{111t + 63}{4}, \frac{211t + 115}{4} \}$ &
			$\{ 0, \frac{39t + 23}{2}, \frac{81t + 41}{4}, 67t + 37 \}$ \\
			$\{ 0, 23t + 15, 33t + 19, 37t + 20 \}$ &
			$\{ 0, 24t + 14, 30t + 17, 50t + 28 \}$ &
			\\*
		\end{longtable*}
		\endgroup
		
	The correctness of these CDFs can be verified by a method analogous to that
used in the proof of \cite[Lemma~2.1]{ZhaoEtAl2024}. To facilitate verification, we provide
complete Python code in \cite{Zenodo}.	
	\end{proof}

	\begin{lemma}\label{36}
		For every integer $g\geq9$, there exists a $(36g,36,4,1)$-CDF with difference leave $\{\,ig:0\leq i\leq35\,\}$.
	\end{lemma}

	\begin{proof}
       Let $36g=108t+36x$, where $t\ge3$ and $x=0,1,2$. A $(36g,36,4,1)$-CDF contains $9t+3x-3$ base blocks.
       Using the $(108,4,1)$-LDF from Lemma~\ref{lem:ldf108},
       we obtain $9t-27$ base blocks of the following nine forms.
		\begin{longtable*}{llll}
			
			\endfirsthead

			\multicolumn{4}{r}{\textit{(Continued on next page)}}\\
			\endfoot
			
			\endlastfoot
			
			$\{0$, & $29t+a_1+i$, & $41t+a_2+2i$, & $a_3+3i\}$,\\
			$\{0$, & $35t+b_1+i$, & $15t+b_2+2i$, & $b_3+3i\}$,\\
			$\{0$, & $49t+c_1+i$, & $31t+c_2+2i$, & $c_3+3i\}$,\\
			$\{0$, & $38t+d_1+i$, & $15t+d_2+2i$, & $3t+d_3+3i\}$,\\
			$\{0$, & $50t+e_1+i$, & $25t+e_2+2i$, & $3t+e_3+3i\}$,\\
			$\{0$, & $52t+f_1+i$, & $41t+f_2+2i$, & $3t+f_3+3i\}$,\\
			$\{0$, & $39t+g_1+i$, & $25t+g_2+2i$, & $6t+g_3+3i\}$,\\
			$\{0$, & $51t+h_1+i$, & $27t+h_2+2i$, & $6t+h_3+3i\}$,\\
			$\{0$, & $53t+k_1+i$, & $43t+k_2+2i$, & $6t+k_3+3i\}$,\\
		\end{longtable*}
				
		\noindent where $1\leq i\leq t-2$, $i\neq \lfloor t/2\rfloor$, and $a_j,b_j,c_j,d_j,e_j,f_j,g_j,h_j,k_j$ for $1\leq j\leq 3$ are given in the following table:

		\begin{center}
			\begingroup
			\footnotesize
			\renewcommand{\arraystretch}{1.14}
			\setlength{\tabcolsep}{3pt}
			\begin{tabular}{@{}l*{6}{c}@{}}
				\toprule
				Coefficient triple & \multicolumn{2}{c}{$x=0$} & \multicolumn{2}{c}{$x=1$} & \multicolumn{2}{c}{$x=2$} \\
				\cmidrule(lr){2-3}\cmidrule(lr){4-5}\cmidrule(lr){6-7}
				& $t$ odd & $t$ even & $t$ odd & $t$ even & $t$ odd & $t$ even \\
				\midrule
				$(a_1,a_2,a_3)$ & $(1,1,2)$ & $(0,0,1)$ & $(11,15,1)$ & $(10,14,2)$ & $(20,29,3)$ & $(20,28,3)$ \\
				$(b_1,b_2,b_3)$ & $(0,1,3)$ & $(1,2,3)$ & $(12,6,3)$ & $(12,7,3)$ & $(23,11,2)$ & $(25,12,4)$ \\
				$(c_1,c_2,c_3)$ & $(0,1,1)$ & $(2,2,2)$ & $(17,13,2)$ & $(17,12,1)$ & $(32,22,1)$ & $(34,23,2)$ \\
				$(d_1,d_2,d_3)$ & $(1,0,1)$ & $(1,1,2)$ & $(13,5,3)$ & $(14,6,4)$ & $(27,12,5)$ & $(25,9,3)$ \\
				$(e_1,e_2,e_3)$ & $(0,0,0)$ & $(1,0,0)$ & $(17,9,2)$ & $(18,10,3)$ & $(34,18,3)$ & $(34,18,4)$ \\
				$(f_1,f_2,f_3)$ & $(0,2,2)$ & $(0,1,1)$ & $(18,16,4)$ & $(18,17,5)$ & $(34,28,4)$ & $(34,29,5)$ \\
				$(g_1,g_2,g_3)$ & $(0,1,2)$ & $(0,1,1)$ & $(14,10,4)$ & $(13,9,4)$ & $(26,17,5)$ & $(26,19,6)$ \\
				$(h_1,h_2,h_3)$ & $(0,0,0)$ & $(0,0,0)$ & $(17,9,3)$ & $(17,9,3)$ & $(34,18,4)$ & $(34,18,4)$ \\
				$(k_1,k_2,k_3)$ & $(0,1,1)$ & $(0,1,2)$ & $(19,17,5)$ & $(19,17,5)$ & $(34,29,6)$ & $(34,29,5)$ \\
				\bottomrule
			\end{tabular}
			\endgroup
		\end{center}
		
		The remaining base blocks are listed below, classified by $x$ and the parity of $t$.

		\begingroup
		\setlength{\LTleft}{2em}
		\setlength{\LTright}{\LTleft}
		\fontsize{9}{12}\selectfont
		\renewcommand{\arraystretch}{1.3}
		\setlength{\tabcolsep}{4pt}
		\setlength{\LTpre}{6pt}
		\setlength{\LTpost}{6pt}
		\begin{longtable*}{@{\extracolsep{\fill}}lll@{}}
			\hline
			\endfirsthead
			\hline
			\endhead
			\multicolumn{3}{r@{}}{\textit{(continued on next page)}}\\
			\endfoot
			\hline
			\endlastfoot
			\multicolumn{3}{l}{ $x=0$, $t$ odd }\\*
			\hline
			$\{ 0, 1, 22t + 2, 102t + 3 \}$ &
			$\{ 0, \frac{3t - 1}{2}, \frac{15t + 1}{2}, 58t \}$ &
			$\{ 0, \frac{3t + 3}{2}, 15t + 1, \frac{111t + 1}{2} \}$ \\
			$\{ 0, 3t - 2, 3t + 1, 46t \}$ &
			$\{ 0, \frac{9t - 1}{2}, 12t - 1, \frac{71t - 1}{2} \}$ &
			$\{ 0, \frac{15t - 3}{2}, 27t - 2, \frac{99t - 1}{2} \}$ \\
			$\{ 0, 9t - 3, 15t - 1, 50t - 1 \}$ &
			$\{ 0, 9t - 2, 34t - 2, 77t - 1 \}$ &
			$\{ 0, 9t - 1, 65t, \frac{155t - 1}{2} \}$ \\
			$\{ 0, \frac{19t - 1}{2}, 27t - 1, 88t - 1 \}$ &
			$\{ 0, 10t - 1, 51t - 1, 92t \}$ &
			$\{ 0, \frac{21t - 3}{2}, 48t - 1, \frac{173t - 1}{2} \}$ \\
			$\{ 0, 11t - 1, 17t - 2, 90t + 1 \}$ &
			$\{ 0, 11t, 55t + 1, 91t \}$ &
			$\{ 0, \frac{23t - 1}{2}, \frac{29t - 3}{2}, \frac{175t - 1}{2} \}$ \\
			$\{ 0, 13t, 33t - 1, 36t + 1 \}$ &
			$\{ 0, 14t - 1, 52t, 89t + 1 \}$ &
			$\{ 0, 19t, 46t + 1, 59t \}$ \\
			$\{ 0, 20t, 45t + 1, 67t + 1 \}$ &
			$\{ 0, 24t + 1, 45t + 2, 61t + 1 \}$ &
			$\{ 0, \frac{49t + 1}{2}, 29t - 1, 29t + 1 \}$ \\
			$\{ 0, 26t, 59t + 2, 70t \}$ &
			$\{ 0, 30t + 1, 45t - 1, 79t \}$ &
			$\{ 0, \frac{73t + 1}{2}, \frac{107t - 1}{2}, 55t \}$ \\*
			\hline
			\multicolumn{3}{l}{ $x=0$, $t$ even }\\*
			\hline
			$\{ 0, 1, 73t, 86t \}$ &
			$\{ 0, \frac{3t}{2} + 1, \frac{37t}{2}, 102t - 1 \}$ &
			$\{ 0, \frac{3t}{2} + 2, 31t + 2, \frac{143t}{2} + 1 \}$ \\
			$\{ 0, 3t - 2, 46t - 2, \frac{117t}{2} - 2 \}$ &
			$\{ 0, 3t + 1, 14t, 55t \}$ &
			$\{ 0, 3t + 2, 31t + 1, 66t - 1 \}$ \\
			$\{ 0, \frac{9t}{2}, \frac{103t}{2}, 59t \}$ &
			$\{ 0, \frac{9t}{2} + 1, 26t + 1, \frac{75t}{2} \}$ &
			$\{ 0, \frac{9t}{2} + 2, 15t + 1, \frac{77t}{2} + 1 \}$ \\
			$\{ 0, 6t - 1, 30t + 1, 91t - 1 \}$ &
			$\{ 0, 6t + 2, 43t + 1, 54t + 1 \}$ &
			$\{ 0, \frac{15t}{2} + 1, \frac{27t}{2} - 1, \frac{137t}{2} \}$ \\
			$\{ 0, 9t - 3, 9t - 1, 29t - 2 \}$ &
			$\{ 0, 9t - 2, 27t - 1, 58t - 1 \}$ &
			$\{ 0, 10t, \frac{61t}{2}, 40t - 1 \}$ \\
			$\{ 0, 13t - 1, 29t, 76t - 2 \}$ &
			$\{ 0, 14t - 1, 38t, 63t + 1 \}$ &
			$\{ 0, \frac{29t}{2} - 1, 34t - 2, \frac{213t}{2} - 3 \}$ \\
			$\{ 0, 15t - 1, 15t + 2, 80t \}$ &
			$\{ 0, 17t, 37t, 49t - 1 \}$ &
			$\{ 0, 19t, 29t - 1, 81t - 1 \}$ \\
			$\{ 0, \frac{45t}{2}, 40t, 73t + 1 \}$ &
			$\{ 0, 37t + 1, 43t - 2, 64t - 1 \}$ &
			$\{ 0, 41t + 1, 44t, 67t + 1 \}$ \\*
			\hline
			\multicolumn{3}{l}{ $x=1$, $t$ odd }\\*
			\hline
			$\{ 0, 2, 40t + 15, 99t + 36 \}$ &
			$\{ 0, \frac{3t - 1}{2}, 20t + 6, 86t + 27 \}$ &
			$\{ 0, \frac{3t + 1}{2}, 31t + 11, 52t + 17 \}$ \\
			$\{ 0, 3t - 2, 27t + 7, 77t + 23 \}$ &
			$\{ 0, 3t + 3, 38t + 12, 108t + 35 \}$ &
			$\{ 0, \frac{9t + 3}{2}, \frac{29t + 7}{2}, \frac{175t + 59}{2} \}$ \\
			$\{ 0, 6t - 1, 12t + 2, 67t + 21 \}$ &
			$\{ 0, 6t, 63t + 20, 81t + 24 \}$ &
			$\{ 0, 6t + 1, 52t + 16, 88t + 29 \}$ \\
			$\{ 0, 6t + 4, 73t + 24, 79t + 29 \}$ &
			$\{ 0, \frac{15t + 5}{2}, \frac{21t + 5}{2}, \frac{207t + 71}{2} \}$ &
			$\{ 0, \frac{15t + 7}{2}, \frac{61t + 23}{2}, \frac{189t + 63}{2} \}$ \\
			$\{ 0, 9t + 1, 65t + 19, 80t + 25 \}$ &
			$\{ 0, \frac{19t + 5}{2}, \frac{71t + 23}{2}, \frac{177t + 59}{2} \}$ &
			$\{ 0, 11t + 2, \frac{25t + 7}{2}, 71t + 23 \}$ \\
			$\{ 0, \frac{23t + 5}{2}, \frac{77t + 25}{2}, \frac{113t + 39}{2} \}$ &
			$\{ 0, 13t + 3, 44t + 15, 78t + 25 \}$ &
			$\{ 0, 13t + 4, 28t + 8, \frac{135t + 43}{2} \}$ \\
			$\{ 0, 16t + 4, 41t + 14, 59t + 19 \}$ &
			$\{ 0, 16t + 5, 39t + 14, 97t + 33 \}$ &
			$\{ 0, 19t + 7, 36t + 11, 95t + 31 \}$ \\
			$\{ 0, \frac{45t + 17}{2}, \frac{73t + 25}{2}, \frac{111t + 37}{2} \}$ &
			$\{ 0, \frac{49t + 17}{2}, 29t + 11, 46t + 16 \}$ &
			$\{ 0, 25t + 9, 47t + 17, 86t + 29 \}$ \\
			$\{ 0, 30t + 12, 47t + 15, 79t + 26 \}$ &
			$\{ 0, \frac{75t + 25}{2}, 45t + 14, 55t + 17 \}$ &
			$\{ 0, 40t + 14, 43t + 13, 43t + 16 \}$ \\*
			\hline
			\multicolumn{3}{l}{ $x=1$, $t$ even }\\*
			\hline
			$\{ 0, 2, 3, 65t + 22 \}$ &
			$\{ 0, \frac{3t}{2} + 2, 25t + 10, 59t + 20 \}$ &
			$\{ 0, \frac{3t}{2} + 3, 3t + 4, 97t + 35 \}$ \\
			$\{ 0, 3t - 2, 33t + 10, 92t + 29 \}$ &
			$\{ 0, 3t - 1, 20t + 5, 62t + 22 \}$ &
			$\{ 0, 3t, 6t + 5, 99t + 34 \}$ \\
			$\{ 0, 3t + 2, 20t + 6, 99t + 35 \}$ &
			$\{ 0, \frac{9t}{2} + 3, \frac{113t}{2} + 19, \frac{179t}{2} + 31 \}$ &
			$\{ 0, \frac{9t}{2} + 5, 15t + 6, 74t + 27 \}$ \\
			$\{ 0, 6t, 44t + 14, 85t + 27 \}$ &
			$\{ 0, 6t + 1, 37t + 12, \frac{117t}{2} + 19 \}$ &
			$\{ 0, 6t + 3, \frac{35t}{2} + 5, 47t + 15 \}$ \\
			$\{ 0, 6t + 4, 27t + 10, 83t + 28 \}$ &
			$\{ 0, \frac{15t}{2} + 3, 28t + 9, 75t + 27 \}$ &
			$\{ 0, 9t, 35t + 9, \frac{207t}{2} + 32 \}$ \\
			$\{ 0, \frac{19t}{2} + 2, \frac{71t}{2} + 12, \frac{141t}{2} + 24 \}$ &
			$\{ 0, 10t + 2, 55t + 18, 91t + 31 \}$ &
			$\{ 0, 11t + 2, 36t + 11, 92t + 30 \}$ \\
			$\{ 0, 11t + 3, 40t + 13, 78t + 25 \}$ &
			$\{ 0, 13t + 3, 32t + 9, 73t + 26 \}$ &
			$\{ 0, 13t + 4, 50t + 17, 63t + 22 \}$ \\
			$\{ 0, \frac{29t}{2} + 4, 22t + 9, 86t + 28 \}$ &
			$\{ 0, 15t + 4, 35t + 11, 80t + 28 \}$ &
			$\{ 0, 22t + 7, 40t + 12, 87t + 28 \}$ \\
			$\{ 0, 29t + 8, 53t + 17, 67t + 21 \}$ &
			$\{ 0, 30t + 9, \frac{109t}{2} + 17, 62t + 21 \}$ &
			$\{ 0, \frac{61t}{2} + 11, 50t + 16, 53t + 19 \}$ \\*
			\hline
			\multicolumn{3}{l}{ $x=2$, $t$ odd }\\*
			\hline
			$\{ 0, 2, 54t + 39, 65t + 45 \}$ &
			$\{ 0, \frac{3t + 1}{2}, 12t + 7, 25t + 17 \}$ &
			$\{ 0, \frac{3t + 3}{2}, 9t + 4, \frac{79t + 51}{2} \}$ \\
			$\{ 0, 3t - 2, 18t + 10, 63t + 39 \}$ &
			$\{ 0, 3t, 9t + 2, 108t + 69 \}$ &
			$\{ 0, 3t + 1, 9t + 1, 52t + 33 \}$ \\
			$\{ 0, 3t + 4, 6t + 3, 64t + 44 \}$ &
			$\{ 0, \frac{9t + 3}{2}, 27t + 17, \frac{189t + 125}{2} \}$ &
			$\{ 0, \frac{15t + 9}{2}, 17t + 10, 79t + 53 \}$ \\
			$\{ 0, 10t + 5, 25t + 16, 87t + 56 \}$ &
			$\{ 0, 10t + 6, 45t + 27, 51t + 33 \}$ &
			$\{ 0, 12t + 9, 30t + 22, 73t + 50 \}$ \\
			$\{ 0, \frac{25t + 17}{2}, 20t + 12, 91t + 61 \}$ &
			$\{ 0, 13t + 8, 32t + 21, 49t + 30 \}$ &
			$\{ 0, 13t + 9, \frac{49t + 33}{2}, 80t + 55 \}$ \\
			$\{ 0, 14t + 9, 45t + 31, 82t + 55 \}$ &
			$\{ 0, 14t + 10, 43t + 30, 97t + 64 \}$ &
			$\{ 0, \frac{29t + 19}{2}, \frac{75t + 49}{2}, \frac{207t + 139}{2} \}$ \\
			$\{ 0, \frac{35t + 21}{2}, \frac{101t + 67}{2}, 72t + 49 \}$ &
			$\{ 0, \frac{37t + 25}{2}, 23t + 16, 38t + 25 \}$ &
			$\{ 0, 20t + 13, 29t + 16, 70t + 45 \}$ \\
			$\{ 0, \frac{41t + 29}{2}, 59t + 41, 79t + 55 \}$ &
			$\{ 0, 21t + 15, 37t + 25, 61t + 42 \}$ &
			$\{ 0, 22t + 16, 44t + 31, 74t + 50 \}$ \\
			$\{ 0, 27t + 15, 27t + 16, 102t + 67 \}$ &
			$\{ 0, 29t + 18, 40t + 25, 67t + 44 \}$ &
			$\{ 0, 30t + 21, 58t + 39, 61t + 44 \}$ \\
			$\{ 0, 32t + 22, 55t + 39, 65t + 46 \}$ &
			$\{ 0, 34t + 23, \frac{71t + 45}{2}, 92t + 61 \}$ &
			$\{ 0, 35t + 23, 55t + 38, 61t + 39 \}$ \\*
			\hline
			\multicolumn{3}{l}{ $x=2$, $t$ even }\\*
			\hline
			$\{ 0, 3, 67t + 47, 92t + 63 \}$ &
			$\{ 0, 4, 49t + 33, 105t + 72 \}$ &
			$\{ 0, \frac{3t}{2} + 2, \frac{47t}{2} + 16, \frac{155t}{2} + 51 \}$ \\
			$\{ 0, \frac{3t}{2} + 3, \frac{25t}{2} + 8, 80t + 55 \}$ &
			$\{ 0, \frac{3t}{2} + 4, \frac{15t}{2} + 5, \frac{15t}{2} + 6 \}$ &
			$\{ 0, 3t - 1, 3t + 1, 94t + 64 \}$ \\
			$\{ 0, 3t + 5, 12t + 6, 91t + 62 \}$ &
			$\{ 0, \frac{9t}{2} + 4, 15t + 9, 77t + 51 \}$ &
			$\{ 0, 6t + 3, 21t + 15, 86t + 57 \}$ \\
			$\{ 0, 6t + 5, 15t + 8, 33t + 21 \}$ &
			$\{ 0, 6t + 6, 49t + 34, 73t + 51 \}$ &
			$\{ 0, \frac{15t}{2} + 4, 12t + 7, 61t + 38 \}$ \\
			$\{ 0, 9t + 5, 38t + 24, 63t + 43 \}$ &
			$\{ 0, 10t + 5, 27t + 17, 47t + 30 \}$ &
			$\{ 0, 10t + 6, 40t + 25, 53t + 33 \}$ \\
			$\{ 0, 11t + 7, 51t + 33, 86t + 55 \}$ &
			$\{ 0, \frac{23t}{2} + 6, 63t + 40, 82t + 54 \}$ &
			$\{ 0, \frac{27t}{2} + 7, \frac{79t}{2} + 26, \frac{179t}{2} + 59 \}$ \\
			$\{ 0, 14t + 7, 39t + 25, 48t + 29 \}$ &
			$\{ 0, 14t + 9, 56t + 38, 79t + 55 \}$ &
			$\{ 0, \frac{29t}{2} + 8, 19t + 13, \frac{73t}{2} + 24 \}$ \\
			$\{ 0, 18t + 11, 61t + 43, 67t + 43 \}$ &
			$\{ 0, 18t + 14, 47t + 32, 91t + 61 \}$ &
			$\{ 0, \frac{39t}{2} + 13, \frac{45t}{2} + 16, \frac{139t}{2} + 47 \}$ \\
			$\{ 0, 20t + 14, 45t + 31, 75t + 52 \}$ &
			$\{ 0, \frac{43t}{2} + 14, \frac{117t}{2} + 38, 79t + 52 \}$ &
			$\{ 0, 23t + 16, 54t + 39, 67t + 46 \}$ \\
			$\{ 0, \frac{49t}{2} + 16, 34t + 21, 77t + 50 \}$ &
			$\{ 0, 27t + 19, 38t + 25, 73t + 48 \}$ &
			$\{ 0, 30t + 22, 39t + 24, 75t + 49 \}$ \\*
		\end{longtable*}
		\endgroup
		
		The correctness of these CDFs can be verified by a method analogous
		to that used in the proof of \cite[Lemma~2.1]{ZhaoEtAl2024}.
		The verification code is available at~\cite{Zenodo}.	
	\end{proof}

	\begin{lemma}\label{lem:cdf-four}
		There exists a $(gh,h,4,1)$-CDF over $\Z_{gh}$ with difference leave
		$\{0,g,\ldots,(h-1)g\}$ in each of the following cases:
		\begin{enumerate}
			\setlength{\itemsep}{0pt}
			\renewcommand{\labelenumi}{(\roman{enumi})}
			\item $h=8$, $g\equiv1\pmod3$, and $g\ge37$;
			\item $h=12$ and $g\ge19$;
			\item $h=18$, $g$ is odd, and $g\ge13$;
			\item $h=24$ and $g\ge13$.
		\end{enumerate}

	\end{lemma}
	
	\begin{proof}
		Put $v=gh$ and use the parametrizations in Table~\ref{tab:cdf-four-summary},
		where $t\ge 3$ for $h\in\{12,18\}$ and $t\ge 4$ for $h\in\{8,24\}$.
		For each admissible choice of the parameters, the required family
		consists of $(v-h)/12$ base blocks and is constructed in two parts:
		a common parametric part and a remaining part.
		The corresponding parametrizations and block counts are summarized
		in Table~\ref{tab:cdf-four-summary}.
		
		\begin{center}
			\small
			\renewcommand{\arraystretch}{1.13}
			\setlength{\tabcolsep}{5pt}
			\begin{tabular}{@{}ccclcc@{}}
				\toprule
				$h$ & $v$ & $x$ & Total blocks & Parametric part & Remaining part\\
				\midrule
				$8$ & $72t+12x+8$ & $0,2,4$ & $6t+x$ & $6t-21$ & $21+x$\\
				$12$ & $72t+12x+12$ & $0,1,\ldots,5$ & $6t+x$ & $6t-18$ & $18+x$\\
				$18$ & $72t+12x+6$ & $1,4$ & $6t+x-1$ & $6t-18$ & $17+x$\\
				$24$ & $72t+12x+12$ & $1,3,5$ & $6t+x-1$ & $6t-21$ & $20+x$\\
				\bottomrule
			\end{tabular}
			\refstepcounter{table}\label{tab:cdf-four-summary}
			\par\smallskip
			\textbf{Table \thetable.} Parametrizations and block counts.
		\end{center}
		
		The base blocks have the following six forms.
		\begin{align*}
			A_{1,i}&=\{0,\,43t+a_1+i,\,31t+a_2+2i,\,8t+a_3+3i\},\\
			A_{2,i}&=\{0,\,23t+b_1+i,\, 5t+b_2+2i,\,8t+b_3+3i\},\\
			A_{3,i}&=\{0,\,41t+c_1+i,\,25t+c_2+2i,\,8t+c_3+3i\},\\
			A_{4,i}&=\{0,\,35t+d_1+i,\, 5t+d_2+2i,\,d_3+3i\},\\
			A_{5,i}&=\{0,\,47t+e_1+i,\,19t+e_2+2i,\,e_3+3i\},\\
			A_{6,i}&=\{0,\,21t+f_1+i,\,13t+f_2+2i,\,f_3+3i\}.
		\end{align*}
		Set
		\[
		I_t=\{1,\ldots,t-2\}\setminus\{\lfloor t/2\rfloor\},
		\qquad
		J_{h,t}=\begin{cases}
			I_t\setminus\{\lfloor t/3\rfloor\},&h\in\{8,24\},\\
			I_t,&h\in\{12,18\}.
		\end{cases}
		\]
		Let
		\[
		\mathcal F_{h,t,x}
		=\{A_{r,i}:1\le r\le3,\ i\in J_{h,t}\}
		\cup\{A_{r,i}:4\le r\le6,\ i\in I_t\}.
		\]
		Thus all six families use the index set $I_t$, with the additional
		exclusion of $\lfloor t/3\rfloor$ from the first three families only
		when $h\in\{8,24\}$.
		
		For concise presentation, write
		$\mathbf a=(a_1,a_2,a_3),\ldots,\mathbf f=(f_1,f_2,f_3)$.
		All six coefficient triples are specified together in
		Table~\ref{tab:cdf-four-coeffs}, according to $h$, $x$, and $t\bmod6$.
		The construction is completed by adjoining the remaining base blocks
		corresponding to the same parameters.
		For $h=12$, the cases $x\in\{0,2,4\}$ and $x=5$ are given in
		\cite[Theorem~4]{zcf} and \cite[Lemma~2.6]{CBIBD4}, respectively.
		The remaining base blocks are given in Appendix~\ref{app0}, classified by $h$, $x$ and $t$.

		\begingroup
		\fontsize{9}{10.5}\selectfont
		\renewcommand{\arraystretch}{1.10}
		\setlength{\tabcolsep}{4.5pt}
		\begin{longtable}{@{}ccc*{6}{c}@{}}
			\caption{Coefficients for the common six-family framework. Here $r=t\bmod6$;
				$*$ denotes all six residue classes. Each bold letter denotes its ordered
				coefficient triple.}\label{tab:cdf-four-coeffs}\\
			\toprule
			$h$ & $x$ & $r$ & $\mathbf a$ & $\mathbf b$ & $\mathbf c$ & $\mathbf d$ & $\mathbf e$ & $\mathbf f$\\
			\midrule
			\endfirsthead
			\multicolumn{9}{l}{\tablename\ \thetable\ (continued)}\\
			\toprule
			$h$ & $x$ & $r$ & $\mathbf a$ & $\mathbf b$ & $\mathbf c$ & $\mathbf d$ & $\mathbf e$ & $\mathbf f$\\
			\midrule
			\endhead
			\midrule
			\multicolumn{9}{r}{\textit{Continued on next page}}\\
			\endfoot
			\bottomrule
			\endlastfoot
			$8$
			& $0$ & $*$ & $(6,4,2)$ & $(2,1,1)$ & $(4,3,3)$ & $(4,2,1)$ & $(6,3,2)$ & $(2,2,0)$ \\
			& $2$ & $1,5$ & $(21,14,4)$ & $(10,4,5)$ & $(19,13,6)$ & $(15,3,1)$ & $(22,10,2)$ & $(7,6,0)$ \\
			& $2$ & $0$ & $(19,16,6)$ & $(12,4,5)$ & $(19,13,4)$ & $(15,3,1)$ & $(22,10,2)$ & $(7,4,0)$ \\
			& $2$ & $2$ & $(21,16,4)$ & $(12,4,5)$ & $(19,13,6)$ & $(15,3,1)$ & $(22,10,2)$ & $(7,6,0)$ \\
			& $2$ & $3$ & $(19,16,6)$ & $(11,4,4)$ & $(20,13,5)$ & $(15,3,1)$ & $(22,10,2)$ & $(7,6,0)$ \\
			& $2$ & $4$ & $(19,16,6)$ & $(12,4,5)$ & $(19,13,4)$ & $(15,3,1)$ & $(22,10,2)$ & $(7,6,0)$ \\
			& $4$ & $0$ & $(33,26,8)$ & $(17,5,9)$ & $(32,20,7)$ & $(25,4,1)$ & $(37,17,2)$ & $(16,11,0)$ \\
			& $4$ & $1$ & $(34,26,9)$ & $(17,5,7)$ & $(31,22,8)$ & $(25,4,1)$ & $(37,17,2)$ & $(16,11,0)$ \\
			& $4$ & $2$ & $(34,26,9)$ & $(17,5,7)$ & $(31,20,8)$ & $(25,4,1)$ & $(37,17,2)$ & $(16,11,0)$ \\
			& $4$ & $3$ & $(34,26,7)$ & $(18,5,8)$ & $(32,20,9)$ & $(25,4,1)$ & $(37,17,2)$ & $(16,11,0)$ \\
			& $4$ & $4$ & $(33,26,8)$ & $(17,5,7)$ & $(32,20,9)$ & $(25,4,1)$ & $(37,17,2)$ & $(16,11,0)$ \\
			& $4$ & $5$ & $(33,26,8)$ & $(19,5,7)$ & $(32,20,9)$ & $(25,4,1)$ & $(37,17,2)$ & $(16,11,0)$ \\
			\midrule
			
			$12$
			& $1$ & $*$ & $(17,13,5)$ & $(8,3,4)$ & $(13,9,3)$ &$(10,2,1)$ & $(16,7,2)$ & $(6,5,0)$ \\
			
			& $3$ & $*$ & $(30,23,10)$ & $(16,5,8)$ & $(27,19,9)$ &$(22,4,1)$ & $(32,13,2)$ & $(14,9,0)$ \\
			
			\midrule
			$18$
			& $1$ & $*$ & $(12,9,5)$ & $(6,3,4)$ & $(11,8,3)$ & $(7,2,1)$ & $(11,5,2)$ & $(4,3,0)$ \\
			& $4$ & $1,3,5$ & $(32,24,10)$ & $(18,5,8)$ & $(32,20,9)$ & $(24,4,1)$ & $(35,15,2)$ & $(14,11,0)$ \\
			& $4$ & $0,2,4$ & $(32,24,10)$ & $(18,5,8)$ & $(30,20,9)$ & $(24,4,1)$ & $(35,15,2)$ & $(16,11,0)$ \\
			\midrule
			$24$
			& $1$ & $0,3,4,5$ & $(15,11,5)$ & $(8,3,4)$ & $(13,9,3)$ & $(12,2,1)$ & $(16,8,2)$ & $(7,5,0)$ \\
			& $1$ & $1,2$ & $(15,12,5)$ & $(8,3,4)$ & $(15,11,6)$ & $(12,2,1)$ & $(16,8,2)$ & $(7,5,0)$ \\
			& $3$ & $0,4$ & $(28,21,8)$ & $(16,4,6)$ & $(27,17,7)$ & $(24,5,1)$ & $(32,15,2)$ & $(14,11,0)$ \\
			& $3$ & $1$ & $(28,21,8)$ & $(16,4,6)$ & $(27,17,7)$ & $(24,5,1)$ & $(30,13,2)$ & $(14,9,0)$ \\
			& $3$ & $2$ & $(28,23,8)$ & $(16,4,6)$ & $(27,17,7)$ & $(24,5,1)$ & $(30,13,2)$ & $(14,11,0)$ \\
			& $3$ & $3$ & $(28,23,8)$ & $(16,4,6)$ & $(27,17,7)$ & $(24,5,1)$ & $(32,15,2)$ & $(14,9,0)$ \\
			& $3$ & $5$ & $(29,23,7)$ & $(16,4,6)$ & $(28,17,8)$ & $(24,5,1)$ & $(32,15,2)$ & $(14,11,0)$ \\
			& $5$ & $0$ & $(43,33,11)$ & $(23,6,9)$ & $(42,26,10)$ & $(34,7,1)$ & $(47,20,2)$ & $(21,17,0)$ \\
			& $5$ & $1$ & $(43,33,11)$ & $(23,6,9)$ & $(40,26,10)$ & $(34,7,1)$ & $(49,20,2)$ & $(21,17,0)$ \\
			& $5$ & $2$ & $(43,33,11)$ & $(23,6,9)$ & $(40,26,10)$ & $(34,7,1)$ & $(47,20,2)$ & $(21,15,0)$ \\
			& $5$ & $3$ & $(43,33,11)$ & $(23,6,9)$ & $(42,26,10)$ & $(36,7,1)$ & $(49,20,2)$ & $(21,13,0)$ \\
			& $5$ & $4$ & $(43,33,11)$ & $(23,6,9)$ & $(42,26,10)$ & $(34,7,1)$ & $(47,20,2)$ & $(21,15,0)$ \\
			& $5$ & $5$ & $(43,33,11)$ & $(23,6,9)$ & $(42,26,10)$ & $(36,7,1)$ & $(47,20,2)$ & $(21,15,0)$ \\
		\end{longtable}
		\endgroup

		The correctness of these CDFs can be verified by a method analogous
		to that used in the proof of \cite[Lemma~2.1]{ZhaoEtAl2024}.
		The verification code is available at~\cite{Zenodo}.
	\end{proof}
	
	We are now ready to prove Theorem~\ref{thm:main}.

	\begin{proof}[Proof of Theorem~\ref{thm:main}]
		The congruence condition and the bound $g\ge5$ are necessary,
		and an exhaustive computer search excludes $(g,h)=(5,12)$.
		It remains to prove sufficiency.
		
		For $h=16$, the cases $g\equiv1\pmod3$ and $7\le g\le16$
		are given in Appendix~\ref{app1}, while all $g\ge19$ with
		$g\equiv1\pmod3$ follow from Lemma~\ref{16}.
		For $h=36$, Appendix~\ref{app2} covers $5\le g\le8$,
		and Lemma~\ref{36} covers all $g\ge9$.
		
		For $h=8,12,18,24$, existence for all admissible $g$ with
		$g\ge37$, $g\ge19$, $g\ge13$, and $g\ge13$, respectively,
		follows from Lemma~\ref{lem:cdf-four}.
		The remaining cases are supplied as follows.
		For $h=8$, the cases $g\equiv1\pmod3$ and $7\le g\le34$
		are given in Appendix~\ref{app3}.
		For $h=12$, the case $g=6$ follows from
		\cite[Lemma~4.2]{GeYin2001}, the cases $g\in\{9,12,15,18\}$ follow from
		\cite[Lemma~2.6]{CBIBD4},
		and the cases $3\nmid g$ and $7\le g\le17$ are given in
		Appendix~\ref{app4}.
		For $h=18$, the cases with odd $g$ and $5\le g\le11$
		are given in Appendix~\ref{app5}.
		For $h=24$, the cases $5\le g\le12$ are given in
		Appendix~\ref{app6}.
	\end{proof}

	\section[Constructions of (25h,h,4,1)-CDFs]{Constructions of $(25h,h,4,1)$-CDFs}
	\label{sec:cdf-spectrum-extension}

	Theorem~\ref{thm:zhao-general} (1) leaves
	$g=25$ and $h\equiv1,5,7,11\pmod{12}$ among its possible exceptions.
	In this section, we establish the existence of $(25h,h,4,1)$-CDFs for all $h>1$ in these four
	congruence classes.

	\begin{lemma}\label{lem:cdf25-five-divisibility}
		For every positive integer $h$ satisfying $5\mid h$ and
		$h\equiv1,5,7,11\pmod{12}$, there exists a $(25h,h,4,1)$-CDF.
	\end{lemma}
	
	\begin{proof}
		The following ten base blocks form a $(125,5,4,1)$-CDF:
		\[
		\begin{gathered}
			\{0,1,22,83\},\quad \{0,4,35,52\},\quad
			\{0,5,12,93\},\quad \{0,2,28,91\},\quad
			\{0,10,23,76\},\\
			\{0,3,18,58\},\quad \{0,9,29,56\},\quad
			\{0,6,39,80\},\quad \{0,8,19,65\},\quad
			\{0,14,30,101\}.
		\end{gathered}
		\]
		Indeed, their directed differences cover every element of
		$\mathbb Z_{125}\setminus\{0,25,50,75,100\}$ exactly once.
		
		Write $h=5m$. The assumed congruences give
		$m\equiv1,5,7,11\pmod{12}$.
		For $m=1$, the displayed blocks suffice.
		Otherwise, $m\ge5$ is odd and $m\ne9$, so an
		$(m,4,1)$-cyclic difference matrix exists by
		\cite{ABEVANS,ZhangFengWang}.
		Applying \cite[Construction~2.1]{ZhaoEtAl2024} gives a
		$(125m,5m,4,1)$-CDF, that is, a $(25h,h,4,1)$-CDF.
	\end{proof}

	\begin{lemma}\label{lem:cdf25-five-coprime}
		Let $h$ be a positive integer satisfying $5\nmid h$ and
		$h\equiv5,7,11\pmod{12}$. If $h\notin\{17,19,23,31,47\}$,
		then there exists a $(25h,h,4,1)$-CDF.
	\end{lemma}
	
	\begin{proof}
		
		Choose $\alpha\in\{2,3,5\}$ such that
		$h\equiv2\alpha+1\pmod{12}$, and put
		$S=\{0,\pm1,\ldots,\pm\alpha\}$ and
		$T=\mathbb Z_{25}\setminus\{0\}$.
		The proof of~\cite[Lemma~2.3]{CBSA} gives an $(h,4,1)$-CDP
		with difference leave $[-2,2]$ for every $h\equiv5\pmod{12}$
		with $h\ge29$. The proof of~\cite[Lemma~2.4]{CBSA} gives an
		$(h,4,1)$-CDP with difference leave $[-3,3]$ for every
		$h\equiv7\pmod{12}$ with $h\ge43$, and one with difference
		leave $[-5,5]$ for every $h\equiv11\pmod{12}$ with $h\ge59$.
		
		Under the hypotheses of the present lemma, the only remaining
		values are $h=7$ and $h=11$. In both cases, $S=\mathbb Z_h$,
		so we may take $\mathcal P=\varnothing$. Thus in every case
		there exists an $(h,4,1)$-CDP $\mathcal P$ satisfying
		$\Delta\mathcal P=\mathbb Z_h\setminus S$.
		
		Work in $G=\mathbb Z_h\times\mathbb Z_{25}$.
		For each $B=(b_0,b_1,b_2,b_3)\in\mathcal P$ and $t\in T$, take $B_t=\{(b_i,it):0\le i\le3\}$, where the second coordinates are computed modulo $25$.
		Let $\mathcal A$ consist of all these blocks.
		Fix $x\in\mathbb Z_h\setminus S$.
		Since $\Delta\mathcal P=\mathbb Z_h\setminus S$,
		there is a unique block $B\in\mathcal P$ and a unique
		ordered pair $(i,j)$ such that $b_i-b_j=x$.
		The corresponding differences in the blocks $B_t$ are
		$(x,(i-j)t)$, with $t\in T$,
		we have $i-j\in\{\pm1,\pm2,\pm3\}$,
		each of which is coprime to $25$. Thus, as $t$ runs through $T$,
		$(i-j)t$ also runs through $T$ exactly once. Hence $\Delta\mathcal A=(\mathbb Z_h\setminus S)\times T$, with every element occurring exactly once.
		
		For $\alpha\in\{2,3,5\}$, let $\mathcal B_\alpha$ consist of the following blocks.
		
		\begingroup
		\thinmuskip=0.5mu\relax
		\allowdisplaybreaks
		\begin{alignat*}{3}
			\alpha=2{:}\enspace &\{(0,0),(0,1),(1,4),(2,3)\},\enspace &&\{(0,0),(0,2),(1,13),(2,6)\},\enspace &&\{(0,0),(0,5),(1,14),(2,20)\},\\
			&\{(0,0),(0,6),(1,1),(2,13)\},\enspace &&\{(0,0),(0,9),(1,7),(2,17)\},\enspace &&\{(0,0),(0,10),(1,2),(2,24)\},\\
			&\{(0,0),(0,11),(1,5),(2,21)\},\enspace &&\{(0,0),(0,12),(1,8),(2,23)\},\enspace &&\{(0,0),(0,3),(2,12),(2,19)\},\\
			&\{(0,0),(0,4),(2,5),(2,22)\}.\\[2pt]
			\alpha=3{:}\enspace &\{(0,0),(0,1),(2,4),(2,12)\},\enspace &&\{(0,0),(0,2),(2,16),(2,21)\},\enspace &&\{(0,0),(0,3),(3,1),(3,8)\},\\
			&\{(0,0),(0,4),(3,6),(3,17)\},\enspace &&\{(0,0),(0,6),(3,15),(3,24)\},\enspace &&\{(0,0),(0,10),(3,7),(3,20)\},\\
			&\{(0,0),(1,10),(2,2),(3,3)\},\enspace &&\{(0,0),(1,23),(2,5),(3,4)\},\enspace &&\{(0,0),(1,15),(2,23),(3,14)\},\\
			&\{(0,0),(1,21),(2,7),(3,16)\},\enspace &&\{(0,0),(1,6),(2,1),(3,19)\},\enspace &&\{(0,0),(1,22),(2,10),(3,12)\},\\
			&\{(0,0),(1,4),(2,9),(3,21)\},\enspace &&\{(0,0),(1,14),(2,8),(3,11)\}.\\[2pt]
			\alpha=5{:}\enspace &\{(0,0),(1,3),(4,24),(5,5)\},\enspace &&\{(0,0),(1,21),(4,18),(5,10)\},\enspace &&\{(0,0),(1,4),(4,7),(5,15)\},\\
			&\{(0,0),(1,22),(4,1),(5,20)\},\enspace &&\{(0,0),(2,1),(3,19),(5,6)\},\enspace &&\{(0,0),(2,7),(3,8),(5,17)\},\\
			&\{(0,0),(2,18),(3,17),(5,8)\},\enspace &&\{(0,0),(2,24),(3,6),(5,19)\},\enspace &&\{(0,0),(1,5),(2,21),(5,14)\},\\
			&\{(0,0),(1,10),(2,22),(5,23)\},\enspace &&\{(0,0),(1,15),(2,3),(5,2)\},\enspace &&\{(0,0),(1,20),(2,4),(5,11)\},\\
			&\{(0,0),(1,2),(3,16),(5,21)\},\enspace &&\{(0,0),(1,14),(3,12),(5,22)\},\enspace &&\{(0,0),(1,11),(3,13),(5,3)\},\\
			&\{(0,0),(1,23),(3,9),(5,4)\},\enspace &&\{(0,0),(0,23),(2,6),(2,17)\},\enspace &&\{(0,0),(0,16),(3,2),(3,14)\},\\
			&\{(0,0),(0,24),(4,3),(4,21)\},\enspace &&\{(0,0),(0,15),(4,5),(4,10)\},\enspace &&\{(0,0),(0,8),(5,1),(5,7)\},\\
			&\{(0,0),(0,22),(5,9),(5,13)\}.
		\end{alignat*}
		\endgroup

		The three families contain $10$, $14$ and $22$ blocks,
		respectively. Direct subtraction gives
		$\Delta\mathcal B_\alpha=S\times T$, with every element
		occurring exactly once. Consequently,
		$\Delta(\mathcal A\cup\mathcal B_\alpha)=\mathbb Z_h\times T$,
		with each element occurring exactly once.
		
		Finally, since $5\nmid h$, the Chinese remainder theorem gives
		the group isomorphism
		\[
		\phi:\mathbb Z_{25h}\longrightarrow\mathbb 	Z_h\times\mathbb Z_{25},
		\qquad x\longmapsto(x\bmod h,x\bmod25),
		\]
		which maps $25\mathbb Z_{25h}$ onto $\mathbb Z_h\times\{0\}$.
		Taking the inverse images of the blocks in
		$\mathcal A\cup\mathcal B_\alpha$ gives the required
		$(25h,h,4,1)$-CDF.
	\end{proof}

	\begin{lemma}\label{lem:cdf25-one-mod-twelve}
		Let $h\ge13$ satisfy $h\equiv1\pmod{12}$ and $5\nmid h$.
		Then there exists a $(25h,h,4,1)$-CDF.
	\end{lemma}
	
	\begin{proof}
		By Theorem~\ref{thm:zfw-small-h}, there exists an $(h,4,1)$-CDF $\mathcal F$.
		Choose a block $B=(b_0,b_1,b_2,b_3)\in\mathcal F$ and put $T=\mathbb Z_{25}\setminus\{0\}$.
		In $G=\mathbb Z_h\times\mathbb Z_{25}$, let $\mathcal A$ consist of the blocks
		$\{(a_i,it):0\le i\le 3\}$ for all $A=(a_0,a_1,a_2,a_3)\in\mathcal F\setminus\{B\}$ and $t\in T$.
		As in the proof of Lemma~\ref{lem:cdf25-five-coprime}, we obtain
		$\Delta\mathcal A=\bigl(\mathbb Z_h\setminus(\{0\}\cup\Delta B)\bigr)\times T$.
		
		To cover the remaining differences, put $U=\{1,7,18,24\}$
		and take the following five quadruples:
		\[
		(0,2,1,6),\quad (0,3,5,12),\quad (0,5,13,10),\quad
		(0,6,22,24),\quad (0,9,6,23).
		\]
		For each of these five quadruples $(c_0,c_1,c_2,c_3)$ and
		each $u\in U$, take the block
		$\{(b_i,uc_i):0\le i\le3\}$.
		These give twenty blocks. Add the six blocks
		$\{(b_i,0),(b_i,8t),(b_j,t),(b_j,7t)\}$ specified below,
		and denote the resulting family of twenty-six blocks by
		$\mathcal B$:
		\[
		\begin{array}{c|cccccc}
			(i,j)&(0,1)&(0,2)&(0,3)&(1,2)&(1,3)&(2,3)\\ \hline
			t&1&2&3&5&6&9
		\end{array}
		\]
		
		For each ordered pair $(i,j)$ in the table, let $t$ be the entry
		in the same column, and write $tU=\{tu:u\in U\}$.
		Among the differences arising from these twenty blocks,
		those with first coordinate $b_j-b_i$ have second coordinates
		covering every element of $T\setminus tU$ exactly once.
		The corresponding six additional block supplies the four
		missing differences $t,7t,-7t,-t$, which form $tU$.
		Thus each difference
		$(b_j-b_i,s)$ with $s\in T$ occurs exactly once.
		Reversing the order of the two points that give this difference
		yields $(b_i-b_j,-s)$. Since $s\mapsto -s$ is a bijection of $T$,
		each difference with first coordinate $b_i-b_j$ and second
		coordinate in $T$ also occurs exactly once. Hence these differences
		cover $\Delta B\times T$ exactly once.

		We now consider the differences with first coordinate zero arising
		from the six additional blocks. For the block corresponding to $t$,
		their second coordinates form $\{\pm8t,\pm6t\}=8tU$.
		The six sets $tU$, with $t\in\{1,2,3,5,6,9\}$, partition $T$.
		Since $\gcd(8,25)=1$,
		the six sets $8tU$ also partition $T$.
		Thus these differences cover $\{0\}\times T$ exactly once.
		Together with the preceding verification, we obtain
		$\Delta\mathcal B=(\{0\}\cup\Delta B)\times T$,
		and hence $\Delta(\mathcal A\cup\mathcal B)=\mathbb Z_h\times T$.
		
		Finally, the Chinese remainder isomorphism
		$\mathbb Z_{25h}\cong\mathbb Z_h\times\mathbb Z_{25}$
		maps $25\mathbb Z_{25h}$ onto $\mathbb Z_h\times\{0\}$.
		Thus $\mathcal A\cup\mathcal B$ gives the required
		$(25h,h,4,1)$-CDF.
	\end{proof}

	\begin{theorem}
		Let $h>1$ be an integer satisfying $h\equiv1,5,7,11\pmod{12}$.
		Then there exists a $(25h,h,4,1)$-CDF.
	\end{theorem}
	
	\begin{proof}
		For $h\in\{17,19,23,31,47\}$, explicit base blocks are given in
		Appendix~\ref{app7}. All remaining cases follow from
		Lemmas~\ref{lem:cdf25-five-divisibility},
		\ref{lem:cdf25-five-coprime}, and
		\ref{lem:cdf25-one-mod-twelve}.
	\end{proof}

	\section{Concluding remarks}
	
	In this paper, we determine the existence spectrum of
	$(gh,h,4,1)$-CDFs for $h\in\{8, 12, 16, 18,$ $24,$ $36\}$ and
	establish the existence of $(25h,h,4,1)$-CDFs for all
	$h>1$ with $h\equiv1,5,7,11\pmod{12}$.
	These results extend the known existence results for cyclic
	relative difference families with block size four. In particular, we resolve cases~(1), (7), and~(11) of
	Theorem~\ref{thm:zhao-general} and substantially narrow the range
	of possible exceptions in cases~(4), (6), (9), and~(10).
	Since a $(gh,h,4,1)$-CDF exists if and only if a strictly cyclic
	$4$-GDD of type $h^g$ exists. By this equivalence, our results also extend the known existence results
	for strictly cyclic $4$-GDDs of type $h^g$.
	
	A natural direction for further research is to develop direct
	constructions of $(gh,h,4,1)$-CDFs and perfect
	$(gh,h,4,1)$-CDFs \cite{ChangMiao} using the frameworks of
	layered difference families and perfect layered difference families.
	Combining such constructions with recursive methods may provide
	a route towards a complete determination of the existence spectra
	of $(gh,h,4,1)$-CDFs and, equivalently, strictly cyclic
	$4$-GDDs of type $h^g$.

	\appendix
	\setcounter{equation}{0}
	\renewcommand\theequation{A.\arabic{equation}}

	\section[Remaining base blocks for h = 8, 12, 18, 24]{Remaining base blocks for $h\in\{8,12,18,24\}$}\label{app0}
	
	\begingroup
	\setlength{\LTleft}{2em}
	\setlength{\LTright}{\LTleft}
	\fontsize{9}{12}\selectfont
	\renewcommand{\arraystretch}{1.3}
	\setlength{\tabcolsep}{4pt}
	\setlength{\LTpre}{6pt}
	\setlength{\LTpost}{6pt}
\begin{longtable}{@{\extracolsep{\fill}}lll@{}}
		\hline
		\endfirsthead
		\hline
		\endhead
		\multicolumn{3}{r@{}}{\textit{(continued on next page)}}\\
		\endfoot
		\hline
		\endlastfoot
		\multicolumn{3}{l}{ $h=8$, $x=0$ and $t\equiv 0\pmod{6}$ }\\*
		\hline
		$\{ 0, 1, 17t + 1, 57t + 8 \}$ &
		$\{ 0, 2, 33t + 6, 69t + 11 \}$ &
		$\{ 0, \frac{3t}{2} + 1, \frac{57t}{2} + 2, \frac{121t}{2} + 6 \}$ \\
		$\{ 0, 3t - 2, 11t - 2, 53t + 4 \}$ &
		$\{ 0, 3t, 7t, 60t + 6 \}$ &
		$\{ 0, \frac{10t}{3}, \frac{53t}{3} + 1, \frac{70t}{3} + 2 \}$ \\
		$\{ 0, 4t - 1, 24t + 2, 55t + 6 \}$ &
		$\{ 0, 4t + 1, 38t + 5, 65t + 7 \}$ &
		$\{ 0, \frac{9t}{2} + 1, \frac{19t}{2} + 2, 28t + 3 \}$ \\
		$\{ 0, 6t + 1, \frac{55t}{2} + 3, 35t + 3 \}$ &
		$\{ 0, 8t + 1, \frac{19t}{2} + 3, \frac{141t}{2} + 8 \}$ &
		$\{ 0, 8t + 2, \frac{49t}{2} + 2, \frac{99t}{2} + 6 \}$ \\
		$\{ 0, 8t + 3, 26t + 4, 50t + 7 \}$ &
		$\{ 0, 11t - 1, 24t + 1, 67t + 6 \}$ &
		$\{ 0, 11t, 33t + 3, 58t + 6 \}$ \\
		$\{ 0, \frac{35t}{3} + 2, \frac{121t}{3} + 4, \frac{148t}{3} + 6 \}$ &
		$\{ 0, 12t + 3, 33t + 5, 39t + 7 \}$ &
		$\{ 0, 14t + 1, \frac{59t}{2} + 2, 33t + 2 \}$ \\
		$\{ 0, \frac{47t}{3} + 1, \frac{97t}{3} + 1, \frac{124t}{3} + 4 \}$ &
		$\{ 0, 19t + 3, \frac{73t}{2} + 4, 49t + 6 \}$ &
		$\{ 0, 26t + 3, 30t + 5, 37t + 4 \}$ \\
\end{longtable}
	\endgroup

	\section[(16g,16,4,1)-CDFs with small values of g]
	{$(16g,16,4,1)$-CDF with difference leave $\left\{ \ ig : 0 \leq i \leq 15 \right\}$, $g \equiv 1 \pmod{3}$ and $7\leq g\leq 16$}
	\label{app1}
	
	\begin{center}
		\begin{longtable}{lllllll}
			
			$g=7$: &
			$\{0, 1, 23, 34\}$,&
			$\{0, 2, 5, 52\}$,&
			$\{0, 4, 16, 40\}$,&
			$\{0, 6, 26, 57\}$,\\&
			$\{0, 8, 17, 46\}$,&
			$\{0, 10, 25, 69\}$,&
			$\{0, 13, 32, 71\}$,&
			$\{0, 18, 45, 82\}$.\\

			$g=10$: &
			$\{0, 1, 19, 57\}$,&
			$\{0, 2, 29, 84\}$,&
			$\{0, 3, 7, 65\}$,&
			$\{0, 5, 53, 64\}$,\\&
			$\{0, 6, 14, 91\}$,&
			$\{0, 9, 25, 138\}$,&
			$\{0, 12, 44, 61\}$,&
			$\{0, 13, 34, 127\}$,\\&
			$\{0, 15, 39, 81\}$,&
			$\{0, 23, 68, 109\}$,&
			$\{0, 26, 54, 97\}$,&
			$\{0, 35, 72, 108\}$.\\

			$g=13$: &
			$\{0, 1, 33, 166\}$,&
			$\{0, 2, 12, 79\}$,&
			$\{0, 3, 56, 97\}$,&
			$\{0, 4, 29, 110\}$,\\&
			$\{0, 5, 63, 120\}$,&
			$\{0, 6, 70, 86\}$,&
			$\{0, 7, 47, 132\}$,&
			$\{0, 8, 23, 69\}$,\\&
			$\{0, 9, 82, 116\}$,&
			$\{0, 11, 48, 148\}$,&
			$\{0, 14, 35, 177\}$,&
			$\{0, 17, 36, 170\}$,\\&
			$\{0, 18, 72, 121\}$,&
			$\{0, 20, 50, 109\}$,&
			$\{0, 22, 84, 112\}$,&
			$\{0, 24, 51, 164\}$.\\

			$g=16$: &
			$\{0, 1, 62, 71\}$,&
			$\{0, 2, 8, 74\}$,&
			$\{0, 3, 46, 87\}$,&
			$\{0, 4, 21, 161\}$,\\&
			$\{0, 5, 105, 150\}$,&
			$\{0, 7, 49, 75\}$,&
			$\{0, 10, 22, 132\}$,&
			$\{0, 11, 50, 165\}$,\\&
			$\{0, 13, 114, 149\}$,&
			$\{0, 14, 34, 153\}$,&
			$\{0, 15, 59, 202\}$,&
			$\{0, 18, 73, 97\}$,\\&
			$\{0, 19, 77, 104\}$,&
			$\{0, 23, 83, 191\}$,&
			$\{0, 25, 63, 92\}$,&
			$\{0, 28, 81, 121\}$,\\&
			$\{0, 30, 82, 200\}$,&
			$\{0, 31, 78, 129\}$,&
			$\{0, 33, 109, 166\}$,&
			$\{0, 36, 125, 162\}$.\\
			
		\end{longtable}
	\end{center}

	\section[(36g,36,4,1)-CDFs with small values of g]
	{$(36g,36,4,1)$-CDF with difference leave $\left\{ \ ig : 0 \leq i \leq 35 \right\}$, and $5\leq g\leq 8$. }
	\label{app2}
	
	\begin{center}
		\begin{longtable}{lllllll}

			$g=5$: &
			$\{0, 1, 87, 89\}$,&
			$\{0, 3, 64, 101\}$,&
			$\{0, 4, 112, 126\}$,&
			$\{0, 6, 19, 48\}$,\\&
			$\{0, 7, 41, 104\}$,&
			$\{0, 11, 32, 168\}$,&
			$\{0, 17, 56, 123\}$,&
			$\{0, 18, 46, 149\}$,\\&
			$\{0, 36, 62, 114\}$,&
			$\{0, 38, 47, 71\}$,&
			$\{0, 51, 59, 158\}$,&
			$\{0, 53, 69, 96\}$.\\
			
			$g=6$: &
			$\{0, 1, 27, 170\}$,&
			$\{0, 2, 121, 196\}$,&
			$\{0, 3, 11, 188\}$,&
			$\{0, 4, 38, 117\}$,\\&
			$\{0, 5, 112, 133\}$,&
			$\{0, 7, 89, 153\}$,&
			$\{0, 9, 50, 101\}$,&
			$\{0, 10, 91, 167\}$,\\&
			$\{0, 17, 33, 52\}$,&
			$\{0, 43, 58, 203\}$,&
			$\{0, 44, 106, 131\}$,&
			$\{0, 55, 100, 123\}$,\\&
			$\{0, 57, 86, 118\}$,&
			$\{0, 65, 105, 142\}$,&
			$\{0, 80, 94, 147\}$.\\

			$g=7$: &
			$\{0, 1, 3, 44\}$,&
			$\{0, 4, 10, 134\}$,&
			$\{0, 5, 24, 156\}$,&
			$\{0, 8, 83, 135\}$,\\&
			$\{0, 9, 103, 164\}$,&
			$\{0, 11, 85, 115\}$,&
			$\{0, 12, 48, 80\}$,&
			$\{0, 13, 73, 194\}$,\\&
			$\{0, 15, 159, 185\}$,&
			$\{0, 17, 55, 89\}$,&
			$\{0, 22, 59, 198\}$,&
			$\{0, 23, 109, 129\}$,\\&
			$\{0, 31, 95, 236\}$,&
			$\{0, 33, 51, 78\}$,&
			$\{0, 46, 99, 138\}$,&
			$\{0, 65, 90, 152\}$,\\&
			$\{0, 66, 116, 173\}$,&
			$\{0, 81, 110, 150\}$.\\
			
			$g=8$: &
			$\{0, 1, 79, 214\}$,&
			$\{0, 2, 121, 237\}$,&
			$\{0, 3, 36, 127\}$,&
			$\{0, 4, 14, 243\}$,\\&
			$\{0, 5, 27, 97\}$,&
			$\{0, 6, 109, 250\}$,&
			$\{0, 7, 149, 211\}$,&
			$\{0, 9, 29, 95\}$,\\&
			$\{0, 11, 125, 182\}$,&
			$\{0, 12, 35, 269\}$,&
			$\{0, 13, 113, 212\}$,&
			$\{0, 17, 162, 247\}$,\\&
			$\{0, 18, 52, 225\}$,&
			$\{0, 21, 47, 155\}$,&
			$\{0, 30, 73, 195\}$,&
			$\{0, 37, 131, 177\}$,\\&
			$\{0, 42, 107, 132\}$,&
			$\{0, 50, 105, 187\}$,&
			$\{0, 60, 129, 190\}$,&
			$\{0, 71, 110, 138\}$,\\&
			$\{0, 87, 102, 170\}$.\\

		\end{longtable}
	\end{center}

	\section[(8g,8,4,1)-CDFs with small values of g]
	{$(8g,8,4,1)$-CDF with difference leave $\left\{ \ ig : 0 \leq i \leq 7 \right\}$, $g \equiv 1 \pmod{3}$ and $7\leq g\leq 34$}
	\label{app3}
	
	\begin{center}
		\begin{longtable}{lllllll}
			$g=7$: &
			$\{0, 9, 13, 50\}$,&
			$\{0, 12, 20, 30\}$,&
			$\{0, 17, 22, 33\}$,&
			$\{0, 24, 25, 27\}$.\\
			
			$g=10$: &
			$\{0, 1, 43, 72\}$,&
			$\{0, 2, 15, 68\}$,&
			$\{0, 3, 7, 61\}$,&
			$\{0, 11, 32, 57\}$,\\&
			$\{0, 16, 47, 52\}$,&
			$\{0, 18, 24, 63\}$.\\
			
			$g=13$: &
			$\{0, 1, 28, 74\}$,&
			$\{0, 2, 10, 97\}$,&
			$\{0, 3, 15, 70\}$,&
			$\{0, 4, 24, 68\}$,\\&
			$\{0, 18, 32, 53\}$,&
			$\{0, 19, 41, 66\}$,&
			$\{0, 33, 56, 62\}$,&
			$\{0, 43, 54, 59\}$.\\
			
			$g=16$: &
			$\{0, 1, 79, 92\}$,&
			$\{0, 2, 56, 118\}$,&
			$\{0, 3, 24, 68\}$,&
			$\{0, 4, 29, 43\}$,\\&
			$\{0, 7, 45, 76\}$,&
			$\{0, 8, 19, 113\}$,&
			$\{0, 9, 42, 70\}$,&
			$\{0, 17, 22, 110\}$,\\&
			$\{0, 27, 53, 73\}$,&
			$\{0, 30, 71, 77\}$.\\
\end{longtable}
	\end{center}

	\section[(12g,12,4,1)-CDFs with small values of g]
	{$(12g,12,4,1)$-CDF with difference leave $\left\{ \ ig : 0 \leq i \leq 11 \right\}$,  $3\nmid g$ and $7\le g\le17$.}
	\label{app4}
	
	\begin{center}
		\begin{longtable}{lllllll}

			$g=7$: &
			$\{0, 1, 5, 65\}$,&
			$\{0, 3, 29, 46\}$,&
			$\{0, 8, 10, 40\}$,&
			$\{0, 11, 34, 47\}$,\\&
			$\{0, 15, 33, 72\}$,&
			$\{0, 16, 22, 75\}$.\\
			
			$g=8$: &
			$\{0, 1, 29, 62\}$,&
			$\{0, 4, 14, 27\}$,&
			$\{0, 6, 42, 57\}$,&
			$\{0, 9, 30, 47\}$,\\&
			$\{0, 20, 22, 25\}$,&
			$\{0, 26, 37, 78\}$,&
			$\{0, 31, 43, 50\}$.\\

			$g=10$: &
			$\{0, 1, 69, 75\}$,&
			$\{0, 2, 7, 43\}$,&
			$\{0, 3, 18, 94\}$,&
			$\{0, 4, 32, 53\}$,\\&
			$\{0, 8, 17, 39\}$,&
			$\{0, 13, 27, 86\}$,&
			$\{0, 16, 35, 72\}$,&
			$\{0, 24, 57, 82\}$,\\&
			$\{0, 42, 54, 65\}$.\\
			
			$g=11$: &
			$\{0, 1, 39, 129\}$,&
			$\{0, 2, 25, 51\}$,&
			$\{0, 5, 15, 78\}$,&
			$\{0, 6, 56, 92\}$,\\
\end{longtable}
	\end{center}

	\section[(18g,18,4,1)-CDFs with small values of g]
	{$(18g,18,4,1)$-CDF with difference leave $\left\{ \ ig : 0 \leq i \leq 17 \right\}$, $g \equiv 1 \pmod{2}$ and $5\leq g\leq 11$}
	\label{app5}
	
	\begin{center}
		\begin{longtable}{lllllll}
			$g=5$: &
			$\{0, 3, 42, 79\}$,&
			$\{0, 4, 38, 82\}$,&
			$\{0, 6, 27, 68\}$,&
			$\{0, 7, 54, 71\}$,\\&
			$\{0, 9, 32, 33\}$,&
			$\{0, 13, 29, 31\}$.\\
			
			$g=7$: &
			$\{0, 1, 11, 17\}$,&
			$\{0, 2, 76, 95\}$,&
			$\{0, 3, 64, 86\}$,&
			$\{0, 4, 24, 58\}$,\\&
			$\{0, 8, 13, 45\}$,&
			$\{0, 9, 69, 108\}$,&
			$\{0, 12, 59, 100\}$,&
			$\{0, 15, 44, 90\}$,\\&
			$\{0, 30, 55, 103\}$,&.\\
			
			$g=9$: &
			$\{0, 1, 47, 121\}$,&
			$\{0, 2, 17, 68\}$,&
			$\{0, 3, 86, 141\}$,&
			$\{0, 4, 65, 150\}$,\\&
			$\{0, 7, 38, 102\}$,&
			$\{0, 10, 44, 50\}$,&
			$\{0, 11, 43, 48\}$,&
			$\{0, 14, 73, 92\}$,\\&
			$\{0, 22, 35, 104\}$,&
			$\{0, 25, 33, 53\}$,&
			$\{0, 26, 75, 132\}$,&
			$\{0, 29, 52, 91\}$.\\
			
			$g=11$: &
			$\{0, 1, 102, 147\}$,&
			$\{0, 2, 6, 172\}$,&
			$\{0, 3, 109, 129\}$,&
			$\{0, 5, 47, 81\}$,\\&
			$\{0, 7, 56, 91\}$,&
			$\{0, 8, 58, 188\}$,&
			$\{0, 13, 59, 186\}$,&
			$\{0, 17, 104, 174\}$,\\&
			$\{0, 21, 40, 100\}$,&
			$\{0, 23, 85, 167\}$,&
			$\{0, 27, 90, 105\}$,&
			$\{0, 36, 74, 169\}$,\\&
			$\{0, 37, 67, 182\}$,&
			$\{0, 43, 57, 118\}$,&
			$\{0, 64, 73, 112\}$.\\
		\end{longtable}
	\end{center}
	
	\section[(24g,24,4,1)-CDFs with small values of g]
	{$(24g,24,4,1)$-CDF with difference leave $\left\{ \ ig : 0 \leq i \leq 23 \right\}$, and $5\leq g\leq 12$}
	\label{app6}
	
	\begin{center}
		\begin{longtable}{lllllll}
			
			$g=5$: &
			$\{0, 1, 69, 83\}$,&
			$\{0, 2, 66, 89\}$,&
			$\{0, 3, 21, 79\}$,&
			$\{0, 11, 19, 28\}$,\\&
			$\{0, 24, 63, 67\}$,&
			$\{0, 26, 32, 48\}$,&
			$\{0, 29, 36, 107\}$,&
			$\{0, 34, 46, 93\}$.\\
			
			$g=6$: &
			$\{0, 1, 71, 129\}$,&
			$\{0, 2, 5, 127\}$,&
			$\{0, 4, 50, 135\}$,&
			$\{0, 10, 89, 115\}$,\\&
			$\{0, 28, 51, 119\}$,&
			$\{0, 32, 69, 77\}$,&
			$\{0, 33, 44, 64\}$,&
			$\{0, 34, 41, 81\}$,\\&
			$\{0, 35, 56, 117\}$,&
			$\{0, 43, 57, 95\}$.\\
			
			$g=7$: &
			$\{0, 1, 44, 75\}$,&
			$\{0, 2, 18, 82\}$,&
			$\{0, 3, 60, 131\}$,&
			$\{0, 4, 10, 62\}$,\\&
			$\{0, 5, 50, 135\}$,&
			$\{0, 8, 87, 146\}$,&
			$\{0, 9, 99, 122\}$,&
			$\{0, 13, 32, 66\}$,\\&
			$\{0, 15, 26, 129\}$,&
			$\{0, 17, 41, 68\}$,&
			$\{0, 20, 67, 96\}$,&
			$\{0, 36, 48, 143\}$.\\
\end{longtable}
	\end{center}

	\section[(25h,h,4,1)-CDFs with small values of h]
	{$(25h,h,4,1)$-CDF with difference leave $\left\{ \ 25i : 0 \leq i \leq h-1 \right\}$, and $h=17,19,23,31$ and $47$}
	\label{app7}
	
	\begin{center}
		\begin{longtable}{lllllll}
			
			$h=17$: &
			$\{0, 1, 27, 223\}$,&
			$\{0, 2, 86, 319\}$,&
			$\{0, 3, 32, 212\}$,&
			$\{0, 4, 56, 358\}$,\\&
			$\{0, 5, 103, 109\}$,&
			$\{0, 7, 16, 392\}$,&
			$\{0, 8, 153, 177\}$,&
			$\{0, 10, 188, 224\}$,\\&
			$\{0, 11, 138, 168\}$,&
			$\{0, 12, 55, 270\}$,&
			$\{0, 13, 126, 165\}$,&
			$\{0, 14, 147, 267\}$,\\&
			$\{0, 15, 89, 111\}$,&
			$\{0, 17, 65, 271\}$,&
			$\{0, 18, 105, 249\}$,&
			$\{0, 19, 116, 185\}$,\\&
			$\{0, 20, 179, 264\}$,&
			$\{0, 21, 93, 290\}$,&
			$\{0, 23, 101, 160\}$,&
			$\{0, 28, 66, 236\}$,\\&
			$\{0, 31, 88, 364\}$,&
			$\{0, 34, 80, 342\}$,&
			$\{0, 35, 82, 142\}$,&
			$\{0, 37, 118, 220\}$,\\&
			$\{0, 41, 99, 239\}$,&
			$\{0, 42, 132, 331\}$,&
			$\{0, 44, 112, 274\}$,&
			$\{0, 45, 115, 191\}$,\\&
			$\{0, 51, 114, 235\}$,&
			$\{0, 53, 148, 291\}$,&
			$\{0, 54, 173, 297\}$,&
			$\{0, 62, 139, 346\}$,\\
\end{longtable}

	\end{center}

\end{document}